\documentclass[11pt,letterpaper,reqno]{amsart}
\usepackage{paper-style}
\usepackage[mathscr]{euscript}
\usepackage{xspace}

\newcommand{\scr}{\mathscr}

\newcommand{\N}{\mathbb{N}}
\newcommand{\Z}{\mathbb{Z}}

\newcommand{\wh}{\widehat}
\newcommand{\wt}{\widetilde}

\renewcommand{\S}{\TextOrMath{\textsection}{\scr{S}}}

\DeclareMathOperator{\Cat}{\mathbf{Cat}}

\newcommand{\inftycat}{\ensuremath{\infty}-category\xspace}
\newcommand{\inftycats}{\ensuremath{\infty}-categories\xspace}

\newcommand{\inftygpds}{\ensuremath{\infty}-groupoids\xspace}

\newcommand{\op}{\mathrm{op}}
\newcommand{\id}{\mathrm{id}}

\newcommand{\Fun}{\mathrm{Fun}}

\DeclareMathOperator{\Map}{Map}
\DeclareMathOperator{\PSh}{PSh}
\DeclareMathOperator{\Sh}{Sh}

\newcommand{\Arr}{\operatorname{Arr}}
\newcommand{\ev}{\mathrm{ev}}

\newcommand{\h}{\mathrm{h}}
\DeclareFontFamily{U}{yoneda}{}
\DeclareFontShape{U}{yoneda}{m}{n}{<-> s*[0.85] dmjhira}{}
\ifdefined\pdfglyphtounicode
  \pdfglyphtounicode{tfm:dmjhira/c48}{3088}% Make the glyph copy as hiragana yo.
\fi
\DeclareRobustCommand{\yo}{\ensuremath{\mathord{\text{%
  \usefont{U}{yoneda}{m}{n}\symbol{"48}}}}}

\newcommand{\D}{\Delta}
\NewCommandCopy{\textPolishL}{\L}
\renewcommand{\L}{\TextOrMath{\textPolishL}{\Lambda}}

\NewCommandCopy{\textGermanSharpS}{\ss}
\renewcommand{\ss}{\TextOrMath{\textGermanSharpS}{\mathbf{sS}}}
\newcommand{\lbl}{_\bullet}
\newcommand{\hc}{\mathrm{hc}}

\DeclareMathOperator{\Ex}{Ex}

\newcommand{\cart}{\mathrm{cart}}

\newcommand{\mono}{\hookrightarrow}

\newcommand{\isoto}{\stackrel{\sim}{\smash{\longrightarrow}\rule{0pt}{0.4ex}}}

\newcommand{\Sp}{\operatorname{Sp}}

\newcommand{\lex}{\mathrm{lex}}

\newcommand{\defn}{\textit}

\newcommand{\inftytopos}{\ensuremath{\infty}-topos\xspace}
\newcommand{\inftytopoi}{\ensuremath{\infty}-topoi\xspace}

\newcommand{\An}{\mathrm{An}}
\renewcommand{\Cat}{\mathrm{Cat}}

\newcommand{\sSet}{\mathrm{sSet}}

\newcommand{\bfCat}{\mathbf{Cat}}
\newcommand{\bfsSet}{\mathbf{sSet}}

\newcommand{\LTop}{\mathcal{L}\mathrm{Top}}

\renewcommand{\PSh}{\operatorname{PSh}}
\newcommand{\Shv}{\operatorname{Shv}}
\renewcommand{\Sh}{\operatorname{\Shv}}

\newcommand{\abs}[1]{\lvert{#1}\rvert}
\newcommand{\fin}{\mathrm{fin}}
\newcommand{\rex}{\mathrm{rex}}
\newcommand{\cclex}{\mathrm{cclex}}

\newcommand{\Lev}{\operatorname{Lev}}
\newcommand{\Uns}{\operatorname{Uns}}

\newcommand{\PSp}{\mathrm{PSp}}
\newcommand{\Exc}{\operatorname{Exc}}

\renewcommand{\Pr}{\mathrm{Pr}}

\newtheorem{introtheorem}{Theorem}

\crefname{introtheorem}{Theorem}{Theorems}
\Crefname{introtheorem}{Theorem}{Theorems}

\newtheorem*{theorem*}{Theorem}

\title{Every \texorpdfstring{$\infty$}{infinity}-topos is a sheaf \texorpdfstring{$\infty$}{infinity}-topos}
\author{Vihaan Dheer}
\address{Department of Mathematics, M/C 253-37, Caltech,\newline
  \hspace*{\parindent}1200 E. California Blvd., Pasadena, CA 91125, USA}
\email{\href{mailto:naahiv@caltech.edu}{naahiv@caltech.edu}}

\begin{document}
\begin{abstract}
We prove that every $(\infty,1)$-topos arises as the category of sheaves of anima on a small $(\infty,1)$-category equipped with a Grothendieck topology, answering a question of Rezk. The classical proof of Giraud's representation theorem for ordinary categories does not generalize directly, as a left exact accessible localization of $\PSh(\scr{C})$ need not arise from a Grothendieck topology on $\scr{C}$. We show, however, that the resulting $(\infty,1)$-topos always admits such a presentation on a possibly different small $(\infty,1)$-category.

Our proof introduces two new methods for studying left exact localizations. First, we develop a theory of topological flat covers, which allows us to express any morphism of presheaves as a sheafification of a morphism between presheaves of finite anima. Second, given any sequence of presheaf categories and cocontinuous functors, we construct an explicit site whose category of sheaves realizes the colimit of the sequence in $\Pr^L$.
\end{abstract}
\maketitle
\begingroup
  \setlength{\parskip}{1pt}% Keep the contents entries closer than body paragraphs.
  \tableofcontents
\endgroup
\newpage

% TODO: figure out if we can make the spacing below the TOC but above the start of Introduction a bit less large-looking.

% !TeX root = ../main.tex
\section{Introduction}\label{sec:introduction}

\subsection{Background and Problem}

Let $\mathcal{X}$ be an ordinary category. A classical theorem of J. Giraud asserts that the following conditions are equivalent:
\begin{enumerate}[label=(\roman*)]
\item There is a small category $C$ and an adjunction
\[
L\colon\PSh(C)\rightleftarrows\mathcal{X}:i
\]
in which $L$ is left exact and $i$ is fully faithful. 
\item $\mathcal{X}$ satisfies the \defn{Giraud axioms}:
\begin{enumerate}[label=(\alph*)]
    \item $\mathcal{X}$ has finite limits.
    \item $\mathcal{X}$ has small coproducts which are disjoint and stable under pullback.
    \item Every equivalence relation in $\mathcal{X}$ is universally effective.
    \item $\mathcal{X}$ has a small generating family.
\end{enumerate}
\item There is a small site $(C,J)$ and an equivalence of categories $\mathcal{X}\simeq\Shv(C,J)$. 
\end{enumerate}
See \cite[Theorem 1.2]{SGA4-IV}. In this case, $\mathcal{X}$ is called a \defn{topos}. The theory of topoi has been extensively developed in the setting of ordinary category theory; see \cite{johnstone-elephant}. In the setting of higher category theory, we have the following theorem due to Lurie:
\begin{theorem*}[\text{\cite[Theorem~2.4.1]{lurie-on-infty-topoi}, \cite[Theorem 6.1.0.6]{HTT}}]
The following conditions are equivalent for an \inftycat $\scr{X}$:
\begin{enumerate}[label=(\roman*)]
\item There is a small \inftycat $\scr{C}$ and an adjunction
\[
L\colon\PSh(\scr{C})\rightleftarrows\scr{X}: i
\]
such that $L$ is left exact, and $i$ is fully faithful and accessible.
\item $\scr{X}$ satisfies the higher Giraud axioms:
\begin{enumerate}[label=(\alph*)]
    \item $\scr{X}$ is presentable.
    \item Colimits in $\scr{X}$ are universal.
    \item Coproducts in $\scr{X}$ are disjoint.
    \item Every groupoid in $\scr{X}$ is effective. 
\end{enumerate}
\end{enumerate}
In this case, $\scr{X}$ is called an \inftytopos.
\end{theorem*}
Up to a technicality regarding accessibility (see \cite[Remark~6.1.0.5]{HTT}), these are indeed the direct analogues of a slight reformulation of the classical representation theorem. The theory of Grothendieck sites generalizes directly to \inftycats, and for any such site $(\scr{C},J)$ the corresponding \inftycat of sheaves $\Shv(\scr{C},J)$ is an \inftytopos. A foundational question in higher topos theory has been whether or not \textit{every} \inftytopos $\scr{X}$ may be realized in this way. The main theorem of this paper resolves this question:
\begin{introtheorem}\label{introthm:main theorem}
For any \inftytopos $\scr{X}$, there is a small \inftycat $\scr{C}$ and a Grothendieck topology $J$ on $\scr{C}$ such that $\scr{X}$ is equivalent to the \inftycat $\Shv(\scr{C},J)$ of sheaves of anima on $(\scr{C},J)$.
\end{introtheorem}
A key difference between the classical and $\infty$-categorical results is that Giraud's representation theorem holds for a fixed presentation of a topos as a left exact localization of presheaves: For an ordinary category $C$, every left exact localization of $\PSh(C)$ is a sheafification for some Grothendieck topology on $C$ itself. As we explain in \cref{sec:prior review}, it is well-known that the corresponding result \textit{fails} for \inftycats: There are left exact accessible localizations $\PSh(\scr{C})\to\scr{X}$ for a small \inftycat $\scr{C}$ which are known to not arise from a Grothendieck topology on $\scr{C}$. Thus, the remaining question is whether we can change $\scr{C}$ and present $\scr{X}$ as sheaves on a possibly different underlying \inftycat. That is precisely what is done here.

% Finally, we remark that while many concrete \inftytopoi used in practice are already defined as sheaf categories, many are not. In fact, there are lots of examples of \textit{specific} \inftytopoi and families of \inftytopoi for which it was previously unknown if they may be presented as sheaf topoi. Some evidence suggests that experts believed they did \textit{not} admit such presentations. Thus our result encompasses these specific questions as well.

\subsection{Previous work}

The question of whether every \inftytopos arises as the \inftycat of sheaves on a site has been raised in various places. Lurie's 2003 paper \cite[\S 2.4]{lurie-on-infty-topoi} already realizes an \inftytopos as a left exact localization of presheaves, and points out that this construction gives no description as sheafification. \textit{Higher Topos Theory} \cite[\S 6.2]{HTT} subsequently establishes a correspondence between Grothendieck topologies on a small \inftycat $\scr{C}$ and topological localizations of $\PSh(\scr{C})$, while observing that not all left exact localizations are topological. 

In 2017, Lehner asked (on the MathOverflow forum) for examples of \inftytopoi that are not presented as sheaf topoi \cite{lehner-mo-273085}. In reply, Lurie described several examples for which he knew of no site presentation, and suggested that hypercompletion of a sheaf topos may provide a counterexample \cite{lurie-mo-273099}. Rezk \cite{rezk-mo-345680} asked explicitly in 2019 if any \inftytopos was known to admit \textit{no} presentation as sheaves on a Grothendieck site; he notes having initially believed there were many examples. We refer the reader to the subsequent discussion there, which summarizes what was known of this problem at the time. Rezk's lecture notes \cite[p. 31]{rezk-leeds} also mention categories of excisive functors for which no site presentation was known. In 2025, Volpe still described the general question as unsettled \cite[Remark~2.21]{volpe-six-operations}.

Anel-Biedermann-Finster-Joyal prove that every \inftytopos is equivalent to sheaves on a \textit{higher site} in their sense, which consists of a small \inftycat $\scr{C}$ as well as a small set $\Sigma$ of morphisms in $\PSh(\scr{C})$. Its category of sheaves $\Shv(\scr{C},\Sigma)$ is the left exact localization generated by $\Sigma$ in $\LTop$. In the special case that $\Sigma$ consists of the covering sieves of a Grothendieck topology, one recovers the ordinary notion of sheaves on a site. Our \cref{introthm:main theorem} demonstrates that every \inftytopos admits such a presentation with $\Sigma$ a collection of covering sieves. See \cite[\S 4.3]{abfj-higher-sheaves}, especially \cite[Lemma 4.3.9 and Proposition 4.3.10]{abfj-higher-sheaves}.

Stenzel defines `higher geometric sheaves' by a descent condition related to so-called higher covering diagrams. It is shown in \cite[Proposition 6.8]{stenzel-higher-geometric-sheaf-theories} that a higher geometric sheaf on an \inftytopos $\scr{X}$ is precisely a presheaf of anima sending colimits to limits. As a consequence, he deduces that $\scr{X}$ is equivalent to the \inftycat of higher geometric sheaves on itself \cite[Theorem 6.9]{stenzel-higher-geometric-sheaf-theories}. This does not address the question here as Stenzel's result uses a much stronger descent condition.      

% \textcolor{red}{Probably change the cites here to footnote references for MO posts.}

\subsection{Other results and methods}

To prove \cref{introthm:main theorem}, we will introduce new techniques to study topological localizations; we believe these may have future applications outside of the main result.
\begin{enumerate}
\item First, the theory of \defn{topological flat covers} (\cref{subsec:topological flat cover}): we discuss the condition of a functor $f\colon\scr{C}\to\scr{D}$ between small \inftycats inducing a topological localization $f_!\colon\PSh(\scr{C})\to\PSh(\scr{D})$ on presheaf topoi.
\item Second, the \defn{level site} construction (\cref{subsec:level site}): we provide a framework for studying a sequential colimit of cocontinuous functors between presheaf categories, taken in the \inftycat of large presentable \inftycats.
\end{enumerate}
The former provides a way to approximate (diagrams of) presheaves by presheaves with better properties. Here, the properties we focus on are related to finite anima (i.e. those generated by finite colimits from a point). For instance, we will prove the following result:
\begin{introtheorem}[topological flat covers]
For every small \inftycat $\scr{A}$, there exists a small \inftycat $\scr{C}$ with finite mapping anima and a functor $p\colon\scr{C}\to\scr{A}$ such that
\[
p_!\colon\PSh(\scr{C})\to\PSh(\scr{A})
\]
is a topological localization. 
\end{introtheorem}
A strengthening of this theorem along with \cref{introthm:main theorem} will also allow us to deduce the following strong localization theorem for \inftytopoi.
\begin{introtheorem}[finite presentation]\label{introthm:finite presentation}
Let $\scr{X}$ be an \inftytopos and $\scr{K}$ a small \inftycat with finite mapping anima. Given a diagram $\scr{K}\to\scr{X}$, there is a small \inftycat $\scr{C}$ as well as a homotopy-commutative diagram
% https://q.uiver.app/#q=WzAsMyxbMSwxLCJcXHNjcntYfSJdLFsxLDAsIlxcUFNoKFxcc2Nye0N9KSJdLFswLDAsIlxcc2Nye0t9Il0sWzIsMF0sWzIsMSwiIiwyLHsic3R5bGUiOnsiYm9keSI6eyJuYW1lIjoiZGFzaGVkIn19fV0sWzEsMCwiTCJdXQ==
\[\begin{tikzcd}
	{\scr{K}} & {\PSh(\scr{C})} \\
	& {\scr{X}}
	\arrow[dashed, from=1-1, to=1-2]
	\arrow[from=1-1, to=2-2]
	\arrow["L", from=1-2, to=2-2]
\end{tikzcd}\]
with the following properties:
\begin{enumerate}
\item $L$ is a topological localization.
\item $\scr{K}\to\PSh(\scr{C})$ factors through presheaves valued in finite anima.
\end{enumerate}
Moreover, we may take $\scr{C}$ to have finite mapping anima.
\end{introtheorem}
In particular, not only can we choose the presenting category of $\scr{X}$ to have finite mapping anima, but we may simultaneously lift such diagrams in $\scr{X}$ to diagrams of presheaves valued in finite anima. Thus even if a concrete site presentation is not available, such a result gives general methods for working with a topological localization.

Our second main additional contribution is the level site construction, whose goal is to describe the colimit in $\Pr^L$ of a sequence of cocontinuous functors between presheaf categories. In \cref{subsec:level site}, we associate a small site $\Lev(F\lbl)$ to such a sequence of colimit-preserving functors $F_{i}\colon\PSh(\scr{C}_i)\to\PSh(\scr{C}_{i+1})$, with an explicit description of its objects and mapping anima. We obtain the following:
\begin{introtheorem}[level site]\label{introthm:level site colimit}
Let $F_i\colon\PSh(\scr{C}_i)\to\PSh(\scr{C}_{i+1})$ be a $\Z_{\geq0}$-indexed sequence of colimit-preserving functors for small \inftycats $\scr{C}_i$.
\begin{enumerate}
\item We have a canonical equivalence $\varinjlim_{i\geq0}\PSh(\scr{C}_i)\simeq\Shv(\Lev(F\lbl))$ in $\Pr^L$.
\item Given a cocone $\PSh(\scr{C}\lbl)\to\scr{X}$ in which each functor $\PSh(\scr{C}_i)\to\scr{X}$ is a left exact accessible localization, the induced functor
\[
\Shv(\Lev(F\lbl))\to\scr{X}
\]
is a left exact accessible localization.
\end{enumerate}
\end{introtheorem}
In fact, the results of \cref{subsec:level site} give an explicit formula for the composite left exact localization
\[
\PSh(\Lev(F\lbl))\to\Shv(\Lev(F\lbl))\to\scr{X},
\]
and the description of its local presheaves is a key element of our proof of \cref{introthm:main theorem}. An essential feature of \cref{introthm:level site colimit} is that the functors $F_i$ need not be left exact (so that the colimit need not be taken in $\LTop$). This generality is necessary for one of the applications in establishing the main theorem.

\begin{remark}[on parameterized spectra]\label{rmk:parameterized spectra 1}
The idea for the level site construction arose in the following manner: A well-known example of an \inftytopos without an obvious site presentation is the category of parameterized spectra $\PSp$. It is not difficult to see that $\PSp$ may be viewed as the fiberwise stabilization of parameterized pointed anima, which we will deduce from a general result about parameterized objects over an \inftytopos (\cref{prop:dominated convergence}). Yet, parameterized pointed anima form a presheaf category, and then \cref{introthm:level site colimit} shows that the fiberwise stabilization is sheaves on the corresponding level site. We obtain from this an explicit and simple site presentation for $\PSp$. This argument is explained in detail in \cref{subsec:example of parameterized spectra}, which was the original motivation for much of this paper.
\end{remark}

\begin{remark}[model independence]\label{rmk:model independence}
We have tried to give a mostly model-independent proof of \cref{introthm:main theorem}, that is, without explicit reference to the theory of simplicial sets.\footnote{This is so that our proof may apply in \defn{synthetic higher category theory}, and hence internally to an \inftytopos (such as the setting of parameterized higher category theory \cite{bdgns-expose-i}). See \cite{SCT}.} As written, \cref{subsec:universal splitting families} as well as all of \cref{sec:main theorem} are model-independent (save for a minor detail regarding lax functoriality in \cref{rmk:lax functoriality of level category}). However, our theory of topological flat covers relies substantially on simplicial categories, and in particular the rigidification theorem (see \cref{subsec:topological flat cover,subsec:finite presentation of presheaves}). We expect that a model-independent proof of the key lifting result \cref{thm:finite presentation lemma} does exist. 
\end{remark}

\subsection{Outline}

We provide a brief sketch for how the additional ingredients discussed in the previous section fit together to eventually prove \cref{introthm:main theorem}. Consider an arbitrary left exact accessible localization $\scr{X}$ of a presheaf category. By a variant of \cref{introthm:finite presentation}, we may replace its defining data with a morphism of presheaves of finite anima. Another technical result (\cref{prop:universal splitting square}), relying crucially on this finiteness, will provide a universal splitting family for this morphism, given in the form of a colimit-preserving endofunctor $K$ of a presheaf category. We apply \cref{introthm:level site colimit} to the sequence $\{K,K,K,\dots\}$, which then gives the original \inftytopos $\scr{X}$ as a compatible retract of a sheaf topos, $\Shv(\scr{C}_0,J_0)\to\scr{X}$.

Now, beginning instead with the presentation $\PSh(\scr{C}_0)\to\Shv(\scr{C}_0,J_0)\to\scr{X}$, we apply the preceding paragraph again to define a second retraction $\Shv(\scr{C}_1,J_1)\to\scr{X}$. Iteratively, we construct a sequence $\PSh(\scr{C}_0)\to\PSh(\scr{C}_1)\to\cdots$ of colimit-preserving functors, each of which admits $\scr{X}$ as a localization, and apply \cref{introthm:level site colimit} once again to obtain a sheaf category with a left exact localization to $\scr{X}$. By adding a small set of extra covering sieves to the level site, this becomes a topological localization, completing the proof of \cref{introthm:main theorem}.

The rest of this paper is organized as follows: \cref{subsec:left exact and topological localization,subsec:infty-connective morphisms} are devoted to reviewing the basic theory of topological localizations employed in the sequel. We advise the acquainted reader to skip to \cref{subsec:example of parameterized spectra}, which is a detailed discussion of our motivating example of parameterized spectra. \cref{sec:finite presentations and flat covers} establishes two steps of the proof of the main theorem, and the notion of topological flat covers is introduced. Finally, in \cref{sec:main theorem}, we define level sites and give their main properties, and then prove the title theorem. % A description of the role of large-language models in the proof of the main theorem is given at the end of the paper. 

\medskip

\noindent\textbf{Conventions}\enspace
We fix uncountable Grothendieck universes $\mathcal{U}\in\mathcal{V}$, and refer to $\mathcal{U}$-small objects as \textit{small}, and $\mathcal{V}$-small objects as large. We work within the simplicial set model (but see \cref{rmk:model independence}), so that \inftycat refers to a quasicategory in the sense of Joyal and Lurie. We write $\An$ and $\Cat_\infty$ for small anima (i.e. spaces or \inftygpds) and small \inftycats respectively, and $\wh{\An},\wh{\Cat}_\infty$ for the corresponding large versions. Unless otherwise specified, an \inftycat or \inftytopos is assumed to be large and locally small, and an anima is assumed to be small. 

For a small \inftycat $\scr{C}$, we write $\PSh(\scr{C})\coloneqq\Fun(\scr{C}^\op,\An)$, and denote the Yoneda embedding by $\yo_{\scr{C}}\colon\scr{C}\mono\PSh(\scr{C})$. If $J$ is a Grothendieck topology on $\scr{C}$, we write $\Shv(\scr{C},J)$ for the full subcategory of sheaves. If $f\colon\scr{C}\to\scr{D}$ is a functor between small \inftycats, we write 
\[
f_!\colon\PSh(\scr{C})\rightleftarrows\PSh(\scr{D}): f^*\qquad f^*\colon\PSh(\scr{D})\rightleftarrows\PSh(\scr{C}):f_*
\]
for the adjunctions given by left and right Kan extension along $f^\op$. If $\scr{E}$ is a cocomplete \inftycat and $F\colon\scr{C}\to\scr{E}$ is a functor, we write $F_!\colon\PSh(\scr{C})\to\scr{E}$ for the corresponding extension by colimits.

We follow the notation of \cite{HTT} regarding the \inftycats $\Pr^L,\Pr^R$, and $\LTop$, so that they are (non-full) subcategories of $\wh{\Cat}_\infty$. If $\scr{D},\scr{D}'\in\Pr^L$, we write $\Fun^L(\scr{D},\scr{D}')\subset\Fun(\scr{D},\scr{D}')$ for the full subcategory spanned by colimit-preserving functors. Unless otherwise specified, we use `localization' to mean reflective localization.
% !TeX root = ../main.tex
\section{Topological localizations of \texorpdfstring{$\infty$}{infinity}-topoi}\label{sec:prior review}

\subsection{Left exact and topological localization}\label{subsec:left exact and topological localization}

We recall the notions of Grothendieck topologies, left exact localizations, and topological localizations in the setting of \inftycats. All of our definitions may be found in \cite[\S 6]{HTT}.

Let $F\colon\scr{C}\to\scr{D}$ be a functor between \inftycats. $F$ is a \defn{(reflective) localization} if it admits a fully faithful right adjoint. In this case, $F$ is determined by inverting a specified class of morphisms, namely
\[
W=\{f\in\operatorname{Mor}(\scr{C}):F(f)\text{ is an equivalence}\},
\]
and $F$ identifies $\scr{C}[W^{-1}]\isoto\scr{D}$. We refer to elements of $W$ as \defn{$F$-equivalences}, and the objects in the essential image of the right adjoint $\scr{D}\to\scr{C}$ as $F$-local objects. Unless otherwise stated, all localizations are implicitly assumed to be reflective.

For convenience, we assume in what follows that the source category $\scr{C}$ of a localization $F\colon\scr{C}\to\scr{D}$ is presentable. In this case, for any $\scr{E}$ restriction induces an equivalence
\[\tag{$*$}
\Fun^L(\scr{D},\scr{E})\isoto\Fun^L_W(\scr{C},\scr{E}).
\]
A small subset $W'\subset W$ \defn{generates the localization $F$} if the same property is satisfied with $W'$ instead of $W$. This condition is equivalent to saying that $W'$ detects $F$-local objects, i.e. $X\in\scr{C}$ is $F$-local whenever
\[
\Map_{\scr{C}}(B,X)\to\Map_{\scr{C}}(A,X)
\]
is an equivalence for all $A\to B$ in $W'$.

Suppose that $\scr{C}$ is presentable and $F\colon\scr{C}\to\scr{D}$ is a localization, with right adjoint $F^R$.
\begin{enumerate}
\item $F$ is a \defn{left exact localization} if $F$ is left exact, i.e. preserves finite limits.  
\item $F$ is an \defn{accessible localization} if the composite $F^RF$ is an accessible functor, i.e. $F^R$ preserves $\kappa$-filtered colimits for some small regular cardinal $\kappa$. 
\end{enumerate}
We note that an accessible localization is generated by a small set of morphisms. An \inftycat $\scr{X}$ is an \defn{$\infty$-topos} if there exists a small \inftycat $\scr{C}$ as well as a left exact accessible localization $\PSh(\scr{C})\to\scr{X}$. We will loosely refer to such a localization as a \defn{presentation of $\scr{X}$}. Once $\scr{X}$ is an \inftytopos, it is presentable, and consequently any left exact localization $\PSh(\scr{C})\to\scr{X}$ is automatically accessible. Thus we will not need to seriously consider accessibility in this paper.

\begin{example}
For any small \inftycat $\scr{C}$, the presheaf category $\PSh(\scr{C})$ is evidently an \inftytopos. In particular $\An$ is an \inftytopos. More generally, it is easy to see that if $\scr{X}$ is an \inftytopos, then so too is $\Fun(\scr{C},\scr{X})$ for any small \inftycat $\scr{C}$. An example of a presentable \inftycat which is not an \inftytopos is $\Cat_\infty$.
\end{example}

The \inftytopoi we focus on here are those equivalent to sheaves on a Grothendieck site (as we will see, this includes all of them). 
\begin{definition}
Let $\scr{C}$ be a small \inftycat. A \defn{Grothendieck topology} on $\scr{C}$ is a Grothendieck topology $J$ on its homotopy category $\h\scr{C}$ in the sense of ordinary category theory. We call the pair $(\scr{C},J)$ a \defn{(Grothendieck) site}. 
\end{definition}
In particular, a Grothendieck topology on $\scr{C}$ consists of choices of \defn{covering sieves} on each object $Y\in\scr{C}$, each of which is a collection of morphisms $\{X_i\to Y\}$ in $\h\scr{C}$ invariant under precomposition. The Yoneda embedding provides a bijective correspondence between sieves on $Y$ and subobjects of $\yo_{\scr{C}}(Y)$ in $\PSh(\scr{C})$, so we generally use the latter description.

Let $(\scr{C},J)$ be a small site and $F\colon\scr{C}^\op\to\An$ a presheaf on $\scr{C}$. Then $F$ is a \defn{sheaf} on $(\scr{C},J)$ or \defn{satisfies $J$-descent} if for each object $Y\in\scr{C}$ and covering sieve $S\mono\yo_{\scr{C}}(Y)$, 
\[
\Map_{\PSh(\scr{C})}(\yo_{\scr{C}}(Y),F)\to\Map_{\PSh(\scr{C})}(S,F)
\]
is an equivalence in $\An$. In other words, by the Yoneda lemma, restriction to the covering sieve $S$ determines the anima $F(Y)$. We write $\Shv(\scr{C},J)\subset\PSh(\scr{C})$ for the full subcategory spanned by the sheaves. The inclusion $i\colon\Shv(\scr{C},J)\mono\PSh(\scr{C})$ always admits a left adjoint
\[
s\colon\PSh(\scr{C})\to\Shv(\scr{C},J)
\]
called \defn{sheafification}. Moreover, $\Shv(\scr{C},J)$ is closed under $\kappa$-filtered colimits for some regular $\kappa$, and $s$ preserves finite limits. Thus $\Shv(\scr{C},J)$ is an \inftytopos, presented by $s$. It follows from the definition that this localization is generated by the covering sieves $S\mono\yo_{\scr{C}}(Y)$ specified by the topology $J$.

As with ordinary categories, topologies on sheaf categories are well-behaved. For instance, we implicitly use the following observation frequently:
\begin{remark}[adding sieves]\label{rmk:adding sieves}
Let $(\scr{C},J)$ be a small site, and $\{U_i\mono V_i\}$ a small family of monomorphisms in $\PSh(\scr{C})$. Define $J'$ to be the topology generated by $J$ and the sieves
\[
\yo(t)\times_{V_i}U_i\mono\yo(t)
\]
for all $i$ and maps $\yo(t)\to V_i$. Then $J'$ is the unique smallest topology containing $J$ for which the $\{U_i\to V_i\}$ are inverted under sheafification. See the proof of \cite[Prop. 6.2.2.9]{HTT}. In particular, a left exact localization factoring through $\PSh(\scr{C})\to\Shv(\scr{C},J)$ and inverting the $\{U_i\to V_i\}$ factors through $\Shv(\scr{C},J')$ as well.
\end{remark}
In ordinary category theory, \textit{all} left exact localizations of $\PSh(C)$ are sheafifications $\PSh(C)\to\Shv(C,J)$ for some Grothendieck topology $J$ on $C$. The failure of this result in higher category theory is related to the existence of $\infty$-connective morphisms in \inftytopoi, which we discuss in \cref{subsec:infty-connective morphisms}. Nonetheless, we can still give a more intrinsic characterization of those localizations of $\PSh(\scr{C})$ which arise as sheafifications on $\scr{C}$.  

\begin{definition}
Let $\scr{C}$ be a presentable \inftycat. A \defn{topological localization of $\scr{C}$} is a left exact localization $\scr{C}\to\scr{D}$ which is generated by a small set of monomorphisms.
\end{definition} 

In particular, every sheafification is a topological localization. We frequently use basic properties of such localizations, such as their being closed under composition. The relevant classification theorem is the following:
\begin{theorem*}[\text{\cite[Prop. 6.2.2.9]{HTT}}]
Let $\scr{C}$ be a small \inftycat. A left exact localization of $\PSh(\scr{C})$ is topological if and only if it is a sheafification for some Grothendieck topology on $\scr{C}$. Moreover, the assignment
\begin{align*}
    \{\text{Grothendieck topologies on $\scr{C}$}\} &\to \{\text{topological localizations of $\PSh(\scr{C})$}\}/{\simeq} \\
    J &\mapsto\Big(\PSh(\scr{C})\to\Shv(\scr{C},J)\Big)
\end{align*}
is a bijection.
\end{theorem*}

We constantly move back and forth between these two perspectives related by the theorem above. In the next section, we will provide multiple examples of non-topological left exact localizations of presheaf categories, and hence presentations $\PSh(\scr{C})\to\scr{X}$ of \inftytopoi which are not sheafifications.

We import some terminology from \cite{abfj-higher-sheaves} regarding localizations of an \inftytopos. 
\begin{definition}
Let $\Sigma$ be a set of morphisms in an \inftytopos $\scr{X}$. The \defn{localization in $\LTop$ presented by $\Sigma$} consists of an \inftytopos $\scr{X}[\Sigma^{-1}]_{\lex}$ equipped with a functor $\scr{X}\to\scr{X}[\Sigma^{-1}]_{\lex}$ satisfying the following properties:
\begin{enumerate}[label=(\roman*)]
\item $\scr{X}\to\scr{X}[\Sigma^{-1}]_{\lex}$ preserves colimits and finite limits, and inverts the maps $\Sigma$.
\item Restriction along $\scr{X}\to\scr{X}[\Sigma^{-1}]_{\lex}$ induces an equivalence
\[
\Fun^{L,\lex}(\scr{X}[\Sigma^{-1}]_{\lex},\scr{Y})\to\Fun^{L,\lex}_\Sigma(\scr{X},\scr{Y})
\]
for all \inftytopoi $\scr{Y}$.
\end{enumerate}
Here $\Fun^{L,\lex}$ denotes the full subcategory of functors preserving colimits and finite limits, and the subscript $\Sigma$ indicates functors inverting $\Sigma$.
\end{definition}
\begin{remark}\label{rmk:localizing topoi 1}
In \cite{abfj-higher-sheaves}, the notation $\scr{X}[\Sigma^{-1}]_{\cclex}$ is used instead. The following fundamental facts about such localizations are proven there:
\begin{enumerate}
\item Provided that $\Sigma$ is small, they always exist and are reflective: The localization $\scr{X}\to\scr{X}[\Sigma^{-1}]_{\lex}$ admits a fully faithful right adjoint \cite[Theorem 4.3.3]{abfj-higher-sheaves}.
\item Any \inftytopos $\scr{Y}$ may be written as $\PSh(\scr{C})[\Sigma^{-1}]_\lex$ for a small set of morphisms of presheaves \cite[Proposition 4.3.10]{abfj-higher-sheaves}.
\end{enumerate}
Strictly speaking, the proof of our main theorem does not rely on these results, but this language is helpful to contextualize various steps. 
\end{remark}

\begin{example}\label{ex:presented an LTop localization by one}
In fact, the family $\Sigma$ of \cref{rmk:localizing topoi 1}(2) may be taken to consist of a single morphism. Suppose $\scr{X}$ is an \inftytopos and $L\colon\PSh(\scr{C})\to\scr{X}$ is a left exact localization, generated by a small set $\{X_i\to Y_i\}$. Then the morphism
\[
f\colon\coprod_i X_i\to \coprod_i Y_i
\]
in $\PSh(\scr{C})$ presents the same localization in $\LTop$, i.e. $\scr{X}\simeq\PSh(\scr{C})[f^{-1}]_\lex$. Indeed, if $F\colon\PSh(\scr{C})\to\scr{Y}$ is a colimit-preserving left exact functor, then $F$ inverts $f$ iff $F$ inverts $X_i\to Y_i$ for all $i$: one direction is clear from coproduct-preservation, and the other follows from disjointness of coproducts and stability under pullback. 
\end{example}

\subsection{Hypercompletion and \texorpdfstring{$\infty$}{infinity}-connectivity}\label{subsec:infty-connective morphisms}

We recall the theory of hypercompletions and cotopological localizations, in order to answer the question `how far' an arbitrary left exact localization of presheaves is from being topological. If $\scr{X}$ is an \inftytopos, we write $*\in\scr{X}$ for its terminal object, and for $n\geq0$ we write
\[
\tau_{\leq n}\colon\scr{X}\rightleftarrows\scr{X}_{\leq n}:i,
\]
for its truncation adjunctions (so that $\scr{X}_{\leq n}$ is the full subcategory of $n$-truncated objects).
\begin{definition}
Let $\scr{X}$ be an \inftytopos.
\begin{enumerate}
\item An object $X\in\scr{X}$ is \defn{$\infty$-connective} if $\tau_{\leq n}X\simeq *$ for all $n\geq0$. 
\item A morphism $f\colon X\to Y$ is \defn{$\infty$-connective} if it is an $\infty$-connective object of the \inftytopos $\scr{X}_{/Y}$.
\item An object $Z\in\scr{X}$ is \defn{hypercomplete} if for each $\infty$-connective morphism $f\colon X\to Y$, 
\[
\Map_{\scr{X}}(Y,Z)\to\Map_{\scr{X}}(X,Z)
\]
is an equivalence.
\end{enumerate}
We write $\scr{X}^\wedge\subset\scr{X}$ for the full subcategory spanned by the hypercomplete objects, which is called the \defn{hypercompletion of $\scr{X}$}. $\scr{X}$ is \defn{hypercomplete} if $\scr{X}^\wedge=\scr{X}$.
\end{definition}
\begin{example}
Let $\scr{C}$ be a small \inftycat. A morphism of $\PSh(\scr{C})$ is $\infty$-connective if and only if it is an equivalence. Indeed, one quickly reduces to showing that the only $\infty$-connective object of $\An$ is $*$. This is clear as a connected anima whose homotopy groups vanish is terminal.
\end{example} 
If $\scr{X}$ is an \inftytopos, then $\scr{X}^\wedge\mono\scr{X}$ admits a left exact left adjoint $L\colon\scr{X}\to\scr{X}^\wedge$. This is a left exact localization whose $L$-equivalences are the $\infty$-connective morphisms and the local objects are the hypercomplete ones. More generally, a \defn{cotopological localization} is a left exact localization $L\colon\scr{X}\to\scr{Y}$ between \inftytopoi in which every $L$-equivalence is $\infty$-connective. We have the following structure result:
\begin{theorem*}[\text{\cite[Proposition 6.5.2.19]{HTT}}]
Every left exact localization $\scr{X}\to\scr{Y}$ of \inftytopoi factors essentially uniquely as $\scr{X}\to\scr{X}'\to\scr{Y}$, where $\scr{X}\to\scr{X}'$ is a topological localization and $\scr{X}'\to\scr{Y}$ is a cotopological localization.
\end{theorem*}

As a consequence, for every presentation $L\colon\PSh(\scr{C})\to\scr{X}$ of an \inftytopos, there is a unique Grothendieck topology $J$ on $\scr{C}$ and a factorization
\[
\PSh(\scr{C})\to\Shv(\scr{C},J)\to\scr{X}
\]
in which $\Shv(\scr{C},J)\to\scr{X}$ is a localization at some $\infty$-connective morphisms. In this case, the topology $J$ is defined explicitly by the property that a sieve $S\mono\yo_{\scr{C}}(x)$ is covering if and only if $L(S)\to L(\yo_{\scr{C}}(x))$ is an equivalence. In such a presentation, $\scr{X}$ sits between a sheaf category and its hypercompletion
\[
\Shv(\scr{C},J)^\wedge\subset\scr{X}\subset\Shv(\scr{C},J).
\]
In particular, hypercompleting a sheaf category which is not already hypercomplete provides an instance of a non-topological localization. The following is a classic such example, which Lurie attributes to Wieland:
\begin{example}[\text{\cite[Warning 7.2.2.31]{HTT}}]
Let $p>0$ be prime, and take $C$ to be the ordinary category of finite quotients $\Z_p/p^n\Z_p$ for all $n\geq0$, with the $\Z_p$-equivariant maps between them. Then the nerve $N(C)$, equipped with the atomic topology (so that all nonempty sieves are covering), has the property that $\Shv(N(C))$ is not hypercomplete. Thus $\PSh(N(C))\to\Shv(N(C))^\wedge$ is a non-topological localization.
\end{example}
We now give a more detailed exposition of an example in Goodwillie calculus, due to Anel-Biedermann-Finster-Joyal, which is also relevant to our discussion in the next section.
\begin{example}[\text{\cite[\S 4.3]{abfj-acyclic-product}}]\label{ex:abfj3 example of goodwillie tower}
Let $\An^\fin_*$ denote the \inftycat of pointed finite anima (see \cref{rmk:on finite anima}), and write $\Exc^n(\An^\fin_*,\An)\subset\Fun(\An^\fin_*,\An)$ for the full subcategory spanned by the $n$-excisive functors. The inclusion admits a left exact left adjoint
\[
P_n\colon\Fun(\An^\fin_*,\An)\to\Exc^n(\An^\fin_*,\An),
\]
presenting $\Exc^n(\An^\fin_*,\An)$ as an \inftytopos. Since $n$-excisive functors are $(n+1)$-excisive, we obtain the \defn{Goodwillie tower} of localizations:
\[
\Fun(\An^\fin_*,\An)\to\cdots\to\Exc^2(\An^\fin_*,\An)\to\Exc^1(\An^\fin_*,\An)\xrightarrow{\ev_*}\An.
\]
According to \cite[Proposition 4.2.1]{abfj-acyclic-product} (used alongside Theorem 4.3.1 and Remark 4.3.6), each localization $P_n$ has the \textit{same} topological part for all $n\geq0$. We have the following series of elementary observations:
\begin{enumerate}
\item We may use the case $P_0\colon\Fun(\An_*^\fin,\An)\to\An$ (given by $f\mapsto f(*)$) to compute the topological parts of all $P_n$. Identifying the source with presheaves on $\An_*^{\fin,\op}$, let $S\mono\Map_{\An_*^\fin}(X,-)$ be a sieve for some finite pointed anima $X$. It is covering for the topological part if and only if
\[
S(*)\mono\Map_{\An^\fin_*}(X,*)\simeq*
\]
is an equivalence, i.e. $S(*)$ is nonempty. As $*$ is terminal, this is clearly equivalent to $S$ itself being nonempty. Therefore the topological part is given by the atomic topology $J_{\mathrm{at}}$, and the Goodwillie tower factors through
\[
\scr{Y}\coloneqq\Shv(\An_*^{\fin,\op},J_{\mathrm{at}})\to\cdots\to\Exc^1(\An_*^\fin,\An)\to\An,
\]
a sequence of necessarily cotopological localizations.
\item Since $\An$ is hypercomplete, $P_0$ factors through the hypercompletion $\scr{Y}^\wedge\isoto\An$. Since there exist excisive, non-constant functors $\An_*^\fin\to\An$, we deduce that $\scr{Y}$ is not itself hypercomplete, and therefore
\[
\ev_*\colon\Fun(\An_*^\fin,\An)\to\An
\]
is a left exact localization which is \defn{not} topological.
\item Since $\scr{Y}\to\An$ is cotopological, it follows formally that $\Exc^n(\An_*^\fin,\An)\to\An$ is cotopological, so $\Exc^n(\An_*^\fin,\An)^\wedge\simeq\An$ by hypercompleteness of $\An$.
\item More generally, it is well-known that each inclusion 
\[
\Exc^n(\An^\fin_*,\An)\subsetneq\Exc^{n+1}(\An^\fin_*,\An)
\] 
is strict, so one deduces that
\[
\Fun(\An_*^\fin,\An)\to\scr{Y}\to\Exc^n(\An^\fin_*,\An)
\]
is the topological-cotopological factorization for $P_n$, with neither map an equivalence, and the right-hand side is \defn{not} hypercomplete for $n\geq1$ with hypercompletion $\An$.
\end{enumerate}
In particular, neither Grothendieck topologies on $\An_*^{\fin,\op}$ nor hypercompletion can distinguish stages of the Goodwillie tower. 
\end{example}

\subsection{Example: Parameterized spectra}\label{subsec:example of parameterized spectra}

Here we will give an application of our general level site construction of \cref{subsec:level site}, as well as \cref{introthm:level site colimit}. Without requiring most of the technical details involved in our proof of the main theorem, we demonstrate that the \inftycat of parameterized spectra has a site presentation, and give a completely explicit description of it. In the process, we prove a so-called `dominated convergence theorem' for parameterization. This example was the motivation for the level site construction.

Denote by $\Sp\coloneqq\Sp(\An_*)$ the stable \inftycat of spectra (e.g. as defined in \cite[\S 1.4]{HA}). A \defn{parameterized spectrum} is an anima $T$ equipped with a functor $T\to\Sp$. The category $\PSp$ of parameterized spectra (over $\An$) is the cartesian unstraightening of the sheaf of \inftycats
\[
\An^\op\to\wh{\Cat}_\infty\qquad T\mapsto\Fun(T,\Sp).
\]
This cartesian fibration has the following well-known equivalent descriptions:
\begin{enumerate}
\item The unstraightening of $T\mapsto\Sp((\An_{/T})_*)$, because
\[
\Fun(T,\Sp)\simeq\Sp(\Fun(T,\An_*))\simeq\Sp((\An_{/T})_*).
\]
The category $(\An_{/T})_*\equiv\An_{T//T}$ is the category of \defn{retractive anima over $T$}, which plays a key role in our discussion.
\item The unstraightening of $T\mapsto\Sp(\An_{/T})\simeq\Sp\otimes\An_{/T}$, since $(\An_{/T})_*\to\An_{/T}$ induces an equivalence on spectrum objects, and the tensor product is taken within $\Pr^L$.
\item The tangent bundle $T\An\to\An$ in the sense of Lurie (see \cite[\S 7.3.1]{HA}).
\item The \inftytopos $\Exc^1(\An^\fin_*,\An)$ over $\An$ studied in \cref{ex:abfj3 example of goodwillie tower} (e.g. \cite[Proposition 7.3.1.10]{HA}).
\end{enumerate}
Due to \cref{ex:abfj3 example of goodwillie tower}, description (4) gives a canonical presentation $\Fun(\An^\fin_*,\An)\to\PSp$, which we saw was not topological. This is one reason that $\PSp$ was previously seen as a good candidate for an \inftytopos which is not a sheaf topos.

Note additionally that the fiber of evaluation $\Exc^1(\An_*^\fin,\An)\to\An$ at $*$ is the full subcategory $\Exc^1_*(\An_*^\fin,\An)$ of reduced excisive functors. Under the standard equivalence of the latter \inftycat with $\Sp$, we obtain a fiber sequence 
\[
\Sp\mono\PSp\xrightarrow{\pi}\An
\]
where the first functor includes spectra over a point, and the latter projects to the base.

In light of description (2) above, Hoyois has studied the following general situation in \cite{hoyois-parametrized-objects}: Let $\scr{X}$ be an \inftytopos, and $\scr{C}$ a presentable \inftycat. We write
\[
\int_{\scr{X}}\scr{C}\to\scr{X}
\]
for the cartesian unstraightening of $X\mapsto\scr{C}\otimes\scr{X}_{/X}$, where $\otimes$ is taken in $\Pr^L$. In particular $\int_{\An}\Sp\simeq\PSp$ over $\An$. In this situation $\int_{\scr{X}}\scr{C}$ is again presentable, and we have the formula
\begin{equation}\label{eq:Hoyois tensor claim}
    \int_{\scr{X}}\scr{C}\simeq\scr{X}\otimes\int_{\An}\scr{C}
\end{equation}
(see \cite[Proof of Corollary 5]{hoyois-parametrized-objects}). He also gives various criteria for $\int_{\scr{X}}\scr{C}$ to be an \inftytopos, e.g. when $\scr{C}$ is stable. We will use the following simple observation:
\begin{proposition}\label{prop:dominated convergence}
Let $\scr{X}$ be an \inftytopos. The functor
\[
\int_{\scr{X}}(-)\colon\Pr^L\to\Pr^L
\]
preserves weakly contractible colimits.
\end{proposition}
Let us address functoriality first: tensoring with the fixed sheaf $X\mapsto\scr{X}_{/X}$ provides the first functor in the composite
\begin{equation}\label{eq:integral functoriality of param}
    \Pr^L\to\Fun(\scr{X}^\op,\Pr^L)\to\Fun(\scr{X}^\op,\wh{\Cat}_\infty)\simeq\operatorname{Cart}(\scr{X})\to\wh{\Cat}_\infty.
\end{equation}
Now let $F\colon\scr{C}\rightleftarrows\scr{D}:G$ be an adjunction of presentable categories. Using the standard explicit construction $\scr{C}\otimes\scr{X}_{/X}\simeq\Fun^{\lim}(\scr{X}^\op_{/X},\scr{C})$, we have the induced adjunction 
\[
F\otimes\id_{\scr{X}_{/X}}\colon\scr{C}\otimes\scr{X}_{/X}\rightleftarrows\scr{D}\otimes\scr{X}_{/X} :G_*
\]
in which the right adjoint is given by postcomposition with $G$. It follows from cartesian transport that the right-hand functors assemble into a map $\int_{\scr{X}}\scr{D}\to\int_{\scr{X}}\scr{C}$ induced by $G$, and that $\int_{\scr{X}}F\dashv\int_{\scr{X}}G$ (by the description of mapping spaces under transport). Note in addition that for a map $u\colon X'\to X$ in $\scr{X}$, transport is given by precomposition with $(u_!)^\op$, which commutes with $G_*$. Thus \cref{eq:integral functoriality of param} factors through $\Pr^L$, and moreover the construction $\int_{\scr{X}}$ respects the adjunctions.
\begin{proof}[Proof (of \cref{prop:dominated convergence})]
By \cref{eq:Hoyois tensor claim} and the fact that $\scr{X}\otimes(-)$ preserves colimits, we may assume $\scr{X}=\An$. Using the description above, we pass to right adjoints and consider limits in $\Pr^R$. If $\scr{C}\lbl\colon I\to\Pr^R$ is a weakly contractible diagram, then the comparison
\[\tag{$*$}
\int_{\An}\varprojlim\nolimits_i\scr{C}_i\to\varprojlim\nolimits_i\int_{\An}\scr{C}_i
\]
is a functor of cartesian fibrations over $\An$, because of the identification $\varprojlim_{i}\An\simeq\An$. For each $T\in\An$, recall that we have canonical equivalences
\[
\scr{C}_i\otimes\An_{/T}\simeq\scr{C}_i\otimes\Fun(T,\An)\simeq\Fun(T,\scr{C}_i)
\]
natural in $T$. Thus, fiberwise over $T$ the map $(*)$ is the equivalence
\[
\Fun(T,\varprojlim\nolimits_i\scr{C}_i)\isoto\varprojlim\nolimits_i\Fun(T,\scr{C}_i),
\]
completing the proof.
\end{proof}

Here is our strategy to exhibit $\PSp$ as sheaves on a site: First, recall that $\Sp=\varprojlim(\cdots\xrightarrow{\Omega}\An_*\xrightarrow{\Omega}\An_*)$ in $\wh{\Cat}_\infty$ and hence $\Pr^R$, and thus
\[
\Sp\simeq\varinjlim\big(\An_*\xrightarrow{\Sigma_*}\An_*\xrightarrow{\Sigma_*}\cdots\big)
\]
in $\Pr^L$. Now \cref{prop:dominated convergence} implies that we have the sequential colimit in $\Pr^L$
\[
\PSp\simeq\varinjlim\Big(\int_{\An}\An_*\xrightarrow{\Sigma_*}\int_{\An}\An_*\xrightarrow{\Sigma_*}\cdots\Big),
\]
which is exactly the setting of our level site result \cref{introthm:level site colimit}, provided that we can exhibit $\int_{\An}\An_*$ as a presheaf category. In fact, this has already been done in \cite[C.2-C.3]{barwick-spectral-mackey-i}: There it is observed that the natural functor
\[\tag{$*$}
\Fun(\D^2/\D^{\{0,2\}},\An)\to\An
\]
(given by evaluation at the identified $0=2$) is a cartesian and cocartesian fibration corresponding to $T\mapsto\An_{T//T}$. Under the canonical equivalences
\[
\An_*\otimes\An_{/T}\simeq\Fun(T,\An_*)\simeq(\An_{/T})_*=\An_{T//T}
\]
natural in $T$, we deduce that $(*)$ is precisely $\int_{\An}\An_*\to\An$. Choosing a small Joyal-fibrant replacement of the simplicial set $\Delta^2/\D^{\{0,2\}}$, we obtain:
\begin{corollary}
The \inftytopos $\PSp$ is equivalent to $\Shv(\scr{C},J)$ for a small site $(\scr{C},J)$.  
\end{corollary}
In fact, we can give an even more natural description of the site. First, let $R$ denote the (nerve of) the ordinary walking retraction $0\xrightarrow{i}1\xrightarrow{r}0$, generated by $ri=1$. Then the obvious map $\D^2/\D^{\{0,2\}}\to R$ is an inner anodyne extension (see \cite[Proposition 4.4.5.6]{HTT}); since $R\cong R^\op$, we deduce that 
\[
\int_{\An}\An_*\simeq\PSh(R),
\]
which we may think of as the category of parameterized pointed spaces, or as `retractive anima'. Indeed the objects on the right-hand side are retractions $S\to T\to S$. Under the identification above, the transition functor $\Sigma_*$ is given by `fiberwise suspension'
\[
\Sigma_*\big(S\to T\to S\big)\simeq \big(S\to S\amalg_T S \to S\big).
\]
\cref{introthm:level site colimit} now says that $\PSp\simeq\Shv(\Lev(\Sigma_*),J_{>})$, and according to \cref{constr:level site construction} we can describe this as follows:
\begin{enumerate}
\item The objects of $\Lev(\Sigma_*)$ consist of $0_n$ and $1_n$ for each $n\geq0$. The representables $\yo(0)$ and $\yo(1)$, viewed over the one-point base $*$ (i.e. in $\An_*$), are the pointed anima $*$ and $S^0$ respectively. Thus $\Sigma^n\yo(0)\simeq *$ and $\Sigma^n\yo(1)\simeq S^n$.
\item Let $m\geq n$. The level category mapping anima formulae show that 
\[
\Map(0_m,0_n)\simeq\Map(1_m,0_n)\simeq\Map(0_m,1_n)\simeq*
\]
with no maps when $m<n$, and $\Map(1_m,1_n)\simeq\Sigma^{m-n}S^0\simeq S^{m-n}$.
\item The description of composition in the level category is given by concatenation of the defining functors. In particular, the nontrivial binary composition laws
\[
\Map(1_n,1_k)\times\Map(1_m,1_n)\to\Map(1_m,1_k)
\]
whenever $m\geq n\geq k$ are precisely $S^{n-k}\times S^{m-n}\to S^{n-k}\wedge S^{m-n}\simeq S^{m-k}$. On the other hand, the composite of the form $1_m\to 0_n\to 1_k$ is simply the basepoint of $S^{m-k}$.
\end{enumerate}
We can describe the topology directly as well. Suppose $W\in\PSh(\Lev(\Sigma_*))$. The criterion of \cref{lem:structure of strictly-later sheaves} shows that $W$ is a sheaf for the $J_{>}$-topology if and only if the canonical maps
\[
W(0_n)\to W(0_{n+1})\qquad W(1_n)\to W(0_{n+1})\times_{W(1_{n+1})} W(0_{n+1})
\]
are equivalences. Setting $T=W(0_0)$ gives a base $T\simeq W(0_n)$ for all $n\geq0$. If we take $E_n\coloneqq W(1_{n})$, the second condition says that $E_n\simeq T\times_{E_{n+1}}T=\Omega_T E_{n+1}$. This is precisely the data of a parameterized spectrum, exhibited purely from the topology.

\section{Finite presentations and flat covers} \label{sec:finite presentations and flat covers}

Our goal in this section is to introduce two tools in the study of \inftytopoi and topological localizations. Both will relate to the technique of approximating presheaves by presheaves of \textit{finite} anima. 
\begin{enumerate}
\item The first, \cref{prop:universal splitting square}, is a technical result establishing the existence of a `universal splitting family' of a morphism of presheaves of finite anima.
\item The second, \cref{thm:finite presentation lemma}, gives a way to write any morphism of presheaves as the sheafification of a morphism of presheaves of finite anima. In fact, we will prove much more general versions of this.
\end{enumerate}
Both results are important steps of our proof of the main theorem (\cref{introthm:main theorem}).

\subsection{Finite anima and universal splitting families} \label{subsec:universal splitting families}

We begin by recalling the notion of finite anima, as well as cotensors of objects of an \inftycat by an anima.

\begin{remark}\label{rmk:on finite anima}
The following subcategories of $\An$ are equal:
\begin{enumerate}[label=(\roman*)]
\item The essential image of the finite simplicial sets under the localization functor $\abs{-}\colon\sSet\to\An$.
\item The smallest full subcategory of $\An$ closed under finite colimits which contains the terminal object.
\end{enumerate}
See e.g. \cite[Proposition 9.2.6.3]{kerodon}. We denote this full subcategory by $\An^\fin\subset\An$. It has the universal property that for any \inftycat $\scr{C}$ with finite colimits, evaluation at the terminal object
\[
\Fun^\rex(\An^\fin,\scr{C})\to\scr{C}
\]
is an equivalence. Indeed, this is the standard description of freely adjoining colimits, $\An^\fin$ being the case of the free \inftycat with finite colimits generated by a point. We also write $\PSh^\fin(\scr{C})$ for the essential image of $\Fun(\scr{C}^\op,\An^\fin)\to\PSh(\scr{C})$. Note that an object of $\PSh^\fin(\scr{C})$ need not be a `\defn{finite presheaf}', which is instead a finite colimit of representable presheaves.
\end{remark}
% \begin{example}\label{ex:subobjects of finite anima}
% If $X\to Y$ is a monomorphism in $\An$ and $Y\in\An^\fin$, then $X\in\An^\fin$. Indeed, this is clear if $Y=*$. Assume $Y=\varinjlim_i Y_i$ is a finite colimit of $Y_i$, and that this property holds for subobjects of $Y_i$. For a monomorphism $X\to Y$, $X\times_Y Y_i\to Y_i$ is a monomorphism, so the source is finite, and then $\varinjlim_i(X\times_Y Y_i)\simeq X$ is finite by universality of colimits.
% \end{example}

\begin{definition}
Let $\scr{C}$ be an \inftycat with an object $Y$ and $T\in\An$. The \defn{cotensor of $Y$ by $T$}, if it exists, is an object $Y^T\in\scr{C}$ equipped with an equivalence
\[
\Map_{\scr{C}}(X,Y^T)\simeq\Map_{\An}(T,\Map_{\scr{C}}(X,Y))
\]
of anima natural in $X$.
\end{definition}
\begin{remark}[properties of cotensors]\label{rmk:observations about cotensors}
Fix an anima $T\in\An$. Here are some basic observations about cotensors from the definition.
\begin{enumerate}
\item Note that for any $X\in\An$, $\varprojlim_{t\in T}X\simeq\Map_{\An}(T,X)$. It readily follows that a cotensor of $X\in\scr{C}$ by $T$ is simply a limit of the constant diagram $T\to\scr{C}$ at $X$. We conclude more generally that in the case of a presheaf category $\PSh(\scr{C})$, a cotensor $F^T$ is precisely $x\mapsto\Map_{\An}(T,F(x))$.
\item A cotensor is a representing object of the presheaf $\Map_{\An}(T,\Map_{\scr{C}}(-,Y))$, and formation of such a presheaf defines a functor
\[
\An^\op\times\scr{C}\to\PSh(\scr{C}).
\] 
Thus, once all cotensors exist, we may choose a cotensor functor $\An^\op\times\scr{C}\to\scr{C}$ sending $(T,X)\mapsto X^T$, unique up to contractible ambiguity.
\item If $X^T$ is a cotensor of $X$ by $T$, we say that a functor $F\colon\scr{C}\to\scr{D}$ \defn{preserves the cotensor $X^T$} if it preserves the corresponding constant-diagram limit. In this case we have a canonical equivalence $F(X^T)\isoto F(X)^T$.
\end{enumerate}
\end{remark}
\begin{example}\label{ex:preservation of finite cotensors}
If $T\in\An^\fin$ and $X\in\scr{C}$, then any functor $F$ preserving finite limits preserves the cotensor $X^T$. Indeed, this follows directly from \cref{rmk:on finite anima}, or in the model-independent framework this is immediate as $T$ is a finite \inftycat.
\end{example}

We use these observations to prove the following result on \defn{universal splitting families}, which is essentially the first step in the proof of \cref{prop:compatible retract theorem}.

\begin{proposition}\label{prop:universal splitting square}
Let $\scr{C}$ be a small \inftycat and $f\colon X\to Y$ be a morphism in $\PSh^{\fin}(\scr{C})$. There is a colimit-preserving functor $K\colon\PSh(\scr{C})\to\PSh(\scr{C})$ equipped with a natural morphism $\varepsilon\colon K\to\id_{\PSh(\scr{C})}$ satisfying the following conditions:
\begin{enumerate}
\item The morphism $\varepsilon_f\colon Kf\to f$ in $\Arr(\PSh(\scr{C}))$ factors through the arrow $1_X$.
\item $\{f\}$ and $\{K(W)\to W:W\in\PSh(\scr{C})\}$ present the same localization in $\LTop$.
\end{enumerate}
\end{proposition}

The idea of the proof is the following: We form the space of naturality squares
% https://q.uiver.app/#q=WzAsNCxbMCwwLCJYKGIpIl0sWzEsMCwiWChhKSJdLFswLDEsIlkoYikiXSxbMSwxLCJZKGEpIl0sWzAsMV0sWzAsMl0sWzEsM10sWzIsM10sWzIsMSwiIiwxLHsic3R5bGUiOnsiYm9keSI6eyJuYW1lIjoiZGFzaGVkIn19fV1d
\[\begin{tikzcd}
	{X(b)} & {X(a)} \\
	{Y(b)} & {Y(a)}
	\arrow[from=1-1, to=1-2]
	\arrow[from=1-1, to=2-1]
	\arrow[from=1-2, to=2-2]
	\arrow[dashed, from=2-1, to=1-2]
	\arrow[from=2-1, to=2-2]
\end{tikzcd}\]
for $f$ associated to a morphism $u\colon a\to b$ equipped with a diagonal filler $Y(b)\to X(a)$ as shown. We view this as a universal factorization family parameterized by $u$. Intuitively, this gives property (1); the second property follows because upon inverting $f$, every square above admits a homotopy-coherent filler.

\begin{proof}[Proof (of \cref{prop:universal splitting square})]
We make frequent use of the properties described in \cref{rmk:observations about cotensors} without further mention. Fix $b\in\scr{C}$. We define the presheaf of squares $R_b$ as the pullback on the left-hand side,
% https://q.uiver.app/#q=WzAsOCxbMCwwLCJSX2IiXSxbMSwwLCJYXntYKGIpfSJdLFsxLDEsIllee1goYil9Il0sWzAsMSwiWV57WShiKX0iXSxbMiwwLCJLX2IiXSxbMywwLCJYXntZKGIpfSJdLFsyLDEsIlxceW8oYilee1xceypcXH19Il0sWzMsMSwiUl9iIl0sWzAsM10sWzMsMl0sWzAsMV0sWzEsMl0sWzAsMiwiIiwxLHsic3R5bGUiOnsibmFtZSI6ImNvcm5lciJ9fV0sWzQsNV0sWzUsN10sWzYsN10sWzQsNl0sWzQsNywiIiwxLHsic3R5bGUiOnsibmFtZSI6ImNvcm5lciJ9fV1d
\begin{equation}\label{eq:formation of universal squares}\begin{tikzcd}
	{R_b} & {X^{X(b)}} & {K_b} & {X^{Y(b)}} \\
	{Y^{Y(b)}} & {Y^{X(b)}} & {\yo(b)} & {R_b}
	\arrow[from=1-1, to=1-2]
	\arrow[from=1-1, to=2-1]
	\arrow["\lrcorner"{anchor=center, pos=0.125}, draw=none, from=1-1, to=2-2]
	\arrow[from=1-2, to=2-2]
	\arrow[from=1-3, to=1-4]
	\arrow[from=1-3, to=2-3]
	\arrow["\lrcorner"{anchor=center, pos=0.125}, draw=none, from=1-3, to=2-4]
	\arrow[from=1-4, to=2-4]
	\arrow[from=2-1, to=2-2]
	\arrow[from=2-3, to=2-4]
\end{tikzcd}\end{equation}
where both maps are defined via functoriality of cotensors; explicitly we have
\[
R_b(a)\simeq\Map(Y(b),Y(a))\underset{\Map(X(b),Y(a))}{\times}{\Map(X(b),X(a))}\simeq\Map_{\Arr(\An)}(f_b,f_a),
\]
justifying the name. For the right-hand square, the map $X^{Y(b)}\to R_b$ is defined via the universal property of the pullback, and $\yo(b)\to R_b$ is defined naturally in $a$ by
\[
\Map_{\scr{C}}(a,b)\to\Map_{\Arr(\An)}(f_b,f_a),
\]
i.e. sending $a\to b$ to its naturality square. By functoriality of pullbacks and cotensors, it is easy to see that the assignments $b\mapsto R_b$ and $b\mapsto K_b$ determine functors $\scr{C}\to\PSh(\scr{C})$. We denote the extension by colimits of the latter functor again by $K\colon\PSh(\scr{C})\to\PSh(\scr{C})$, and the extension of the natural transformation $b\mapsto (K_b\to\yo(b))$ by $\varepsilon\colon K\to\id$.

\textit{Property (1)}: Denote by $K^R$ the right adjoint to $K$, which is given by the formula
\[
(K^RU)(b)\simeq\Map_{\PSh(\scr{C})}(K_b,U)
\]
naturally in $b$. The assignment $b\mapsto\big(K_b\to X^{Y(b)}\big)$ is equivalent to an assignment $b\mapsto\big(Y(b)\to\Map(K_b, X)\big)$ naturally in $b$, i.e. a map $Y\to K^RX$. Likewise the map $K\to\id$ is adjoint to a map $\id\to K^R$, and this fits into two commutative triangles
% https://q.uiver.app/#q=WzAsNCxbMCwwLCJYIl0sWzAsMSwiWSJdLFsxLDAsIkteUlgiXSxbMSwxLCJLXlIgWSJdLFsxLDNdLFswLDJdLFsyLDNdLFsxLDJdLFswLDFdXQ==
\[\begin{tikzcd}[sep=scriptsize]
	X & {K^RX} \\
	Y & {K^R Y}
	\arrow[from=1-1, to=1-2]
	\arrow[from=1-1, to=2-1]
	\arrow[from=1-2, to=2-2]
	\arrow[from=2-1, to=1-2]
	\arrow[from=2-1, to=2-2]
\end{tikzcd}\]
in $\PSh(\scr{C})$. The homotopies in the right-hand square of \cref{eq:formation of universal squares} identify the outer square with the naturality constraint of $\id\to K^R$, by construction. The same holds upon passing to left adjoints, providing the composite
% https://q.uiver.app/#q=WzAsNixbMCwwLCJLWCJdLFswLDEsIktZIl0sWzIsMCwiWCJdLFsyLDEsIlkiXSxbMSwwLCJYIl0sWzEsMSwiWCJdLFswLDFdLFs0LDUsIiIsMSx7ImxldmVsIjoyLCJzdHlsZSI6eyJoZWFkIjp7Im5hbWUiOiJub25lIn19fV0sWzQsMiwiIiwxLHsibGV2ZWwiOjIsInN0eWxlIjp7ImhlYWQiOnsibmFtZSI6Im5vbmUifX19XSxbNSwzXSxbMiwzXSxbMSw1XSxbMCw0XV0=
\[\begin{tikzcd}[sep=scriptsize]
	KX & X & X \\
	KY & X & Y
	\arrow[from=1-1, to=1-2]
	\arrow[from=1-1, to=2-1]
	\arrow[equals, from=1-2, to=1-3]
	\arrow[equals, from=1-2, to=2-2]
	\arrow[from=1-3, to=2-3]
	\arrow[from=2-1, to=2-2]
	\arrow[from=2-2, to=2-3]
\end{tikzcd}\]
as a composition $\D^2\to\Arr(\PSh(\scr{C}))$ with long edge $Kf\to f$.

\textit{Property (2)}: Let $\scr{X}$ be an \inftytopos and $G\colon\PSh(\scr{C})\to\scr{X}$ be a left exact colimit-preserving functor. Since $X$ and $Y$ are valued in finite anima, $G$ preserves all cotensors formed above by \cref{ex:preservation of finite cotensors}.
\begin{enumerate}
\item[$(\Rightarrow)$] Assume $Gf$ is an equivalence. We may check that $GK\to G$ is a componentwise equivalence on the representables. Since $G$ preserves pullbacks and cotensors, applying $G$ to both pullbacks of \cref{eq:formation of universal squares} provides cartesian squares of cotensors formed in $\scr{X}$. The right-hand map of the left-hand square becomes an equivalence, thus $G(R_b)\isoto G(Y)^{Y(b)}$ is one as well. Since $G(X)^{Y(b)}\to G(Y)^{Y(b)}$ is an equivalence, we see that $G(X)^{Y(b)}\to G(R_b)$ is as well. Thus $G(K_b)\isoto G(\yo(b))$.
\item[$(\Leftarrow)$] Assume that $GK\isoto G$ is an equivalence. Applying $G$ to property (1) gives, in particular, a commutative square 
% https://q.uiver.app/#q=WzAsNCxbMCwwLCJHS1giXSxbMCwxLCJHS1kiXSxbMSwwLCJHWCJdLFsxLDEsIkdZIl0sWzAsMiwiXFxzaW1lcSJdLFsxLDMsIlxcc2ltZXEiXSxbMiwzXSxbMCwxXSxbMSwyXV0=
\[\begin{tikzcd}
	GKX & GX \\
	GKY & GY
	\arrow["\simeq", from=1-1, to=1-2]
	\arrow[from=1-1, to=2-1]
	\arrow[from=1-2, to=2-2]
	\arrow[from=2-1, to=1-2]
	\arrow["\simeq", from=2-1, to=2-2]
\end{tikzcd}\]
in $\h\scr{X}$ with horizontal isomorphisms. The lower one (resp. upper one) makes $GX\to GY$ a split epimorphism (resp. $GKX\to GKY$ a split monomorphism). Thus we conclude $GX\isoto GY$.
\end{enumerate}
\end{proof}
As is clear in the proof, pointwise finiteness of the presheaves $X$ and $Y$ was the key assumption providing the splitting family. In the next two sections, we provide general methods to obtain such presheaves.

\subsection{Topological flat covers}\label{subsec:topological flat cover}

Our focus is the following definition:

\begin{definition}\label{defn:topological flat cover}
Let $p\colon\scr{C}\to\scr{A}$ be a functor between small \inftycats. $p$ is a \defn{flat cover} (resp. \defn{topological flat cover}) if the induced functor
\[
p_!\colon\PSh(\scr{C})\to\PSh(\scr{A})
\]
is a left exact (resp. topological) localization.
\end{definition}

In other words, a map $\scr{C}\to\scr{A}$ is a topological flat cover if $\scr{C}$ admits a Grothendieck topology such that $(\scr{C},J_\scr{C})\to(\scr{A},J_{\mathrm{trivial}})$ is a `Morita equivalence of sites'
\[
p^*\colon\Shv(\scr{A},J_{\mathrm{trivial}})\isoto\Shv(\scr{C},J_\scr{C}).
\]
In \cite{mclarty-one-way-site}, McLarty introduces the terminology of flat covers in the setting of ordinary topos theory, and shows that it is equivalent to the corresponding notion of topological flat cover. However, we already saw that this fails for $\infty$-categories: The map $p\colon\An^{\fin,\op}_*\to*$ induces $p_!=\varinjlim\colon\Fun(\An^{\fin}_*,\An)\to\An$, which is just evaluation at the terminal object $*\in\An^\fin_*$. In \cref{ex:abfj3 example of goodwillie tower} it was shown that $p_!$ is a left exact but non-topological localization.

\begin{lemma}\label{lem:structure of top flat covers}
The class of topological flat covers between small \inftycats contains the equivalences, is closed under composition, and is closed under finite products.
\begin{proof}
That it contains the equivalences and is closed under composition is obvious from the corresponding properties of topological localizations. To see closure under finite products, it therefore suffices to check the case $\id_{\scr{K}}\times p\colon\scr{K}\times\scr{C}\to\scr{K}\times\scr{A}$ where $p$ is a topological flat cover. Indeed, by currying it is clear that
\[
(1\times p)_!\colon\PSh(\scr{K}\times\scr{C})\to\PSh(\scr{K}\times\scr{A})
\]
is a left exact localization, and simply applies $p_!$ pointwise at each $k\in\scr{K}$. It follows that if sieves $\{S\mono\yo_{\scr{C}}(x)\}$ generate the localization $p_!$, then the sieves
\[
\yo_{\scr{K}}(k)\boxtimes S\mono\yo_{\scr{K}}(k)\boxtimes\yo_{\scr{C}}(x)=\yo_{\scr{K}\times\scr{C}}(k,x)
\] 
generate $(1\times p)_!$.
\end{proof}
\end{lemma}

In what follows, we use the standard theory of simplicial categories (i.e. ordinary small categories enriched in $\mathbf{sSet}$) described in \cite{kerodon}. We write $\bfCat_\D$ for the ordinary category of small simplicial categories, and 
\[
\mathfrak{C}\colon\bfsSet\rightleftarrows\bfCat_\D:N_\hc
\]
for the standard homotopy-coherent nerve adjunction. If $A$ is a simplicial category, we will write $\Ex^\infty{A}$ for the corresponding simplicial category obtained by applying $\Ex^\infty$ to each mapping object; this is well-defined as $\Ex^\infty$ preserves finite products. 

Recall that a simplicial category $A$ is \defn{finite} if it has finitely many objects and $A(x,y)$ is a finite simplicial set for each $x,y\in A$. It is well-known that a finite simplicial category is compact in the category of small simplicial categories, so applying this observation to $\mathfrak{C}[\D^n]$ one deduces that $N_\hc$ preserves filtered colimits.

Versions of the following construction have appeared in various places, likely first in \cite{segal-classifying-spaces} in the setting of topological categories. More recently, \cite{mclarty-one-way-site} introduces the definition for ordinary categories and uses it to prove an analogue of \cref{prop:unraveling of A}. 

\begin{construction}\label{defn:associated graded simplicial cat}
Let $A$ be a small simplicial category. We define a new simplicial category $A^\sharp$ with the following data:
\begin{enumerate}[start=0]
\item The objects of $A^\sharp$ are pairs $(n,x)$ where $n\in\Z_{\geq0}$ and $x$ is an object of $A$. 
\item The mapping objects are defined by the formula
\[
A^\sharp\big( (m,x), (n,y) \big) \coloneqq \begin{cases}
    A(x,y) & m> n  \\
    \D^0 & m=n, x=y \\
    \varnothing & \text{otherwise}
\end{cases}
\]
with $1_{(m,x)}$ being the unique 0-simplex of the corresponding object. 
\item If $l>m>n$, then the composition law
\[
A^\sharp\big( (m,y), (n,z) \big)\times A^\sharp\big( (l,x), (m,y) \big)\to A^\sharp\big( (l,x), (n,z) \big)
\]
is given by composition in $A$; if $(l,x)=(m,y)$ or $(m,y)=(n,z)$, it is the corresponding projection, and otherwise it is $\varnothing\to A^\sharp((l,x),(n,z))$.
\end{enumerate}
There is a canonical forgetful map $r\colon A^\sharp\to A$ sending $(m,x)\mapsto x$, defined on mapping objects either by the identity, empty map, or by $\D^0\to A(x,x)$ selecting $1_x$.
\end{construction}
It is straightforward to check that composition is strictly associative and that $r\colon A^\sharp\to A$ is a well-defined simplicial functor. By definition, the only non-identity maps in $A^\sharp$ are strictly degree-reducing. Clearly, if $A$ is locally Kan then $A^\sharp$ is too.
\begin{remark}
We have a canonical shift functor $\Sigma\colon A^\sharp\to A^\sharp$ given by $(m,x)\mapsto(m+1,x)$, which is given by the identity on all mapping objects. Likewise, there is a simplicial natural transformation $\Sigma\to\id_{A^\sharp}$ sending $(n+1,x)\to (n,x)$ tagged by $1_x$. More generally, we can form the simplicial functor 
\[
\Z_{\geq0}^\op\times A^{\sharp}\to A^{\sharp}\qquad \big(k,(m,x)\big)\mapsto(m+k,x)
\]
recording the strict sequence $\cdots\to\Sigma^2\to\Sigma^1\to\Sigma^0=\id$.
\end{remark}
\begin{proposition}\label{prop:unraveling of A}
Let $A$ be a small, locally Kan simplicial category. The induced functor $r\coloneqq N_\hc(r)\colon N_\hc(A^\sharp)\to N_\hc(A)$ is a topological flat cover.
\begin{proof}
Let $X$ be a presheaf and fix $a\in A$. The previous remark induces a functor $\Z^\op_{\geq0}\to\Fun(N_\hc(A^\sharp),N_\hc(A^\sharp))$, which we may use to get a  functor
\[
\Z_{\geq0}\to\Fun\big(\PSh(N_\hc(A^\sharp)),\An\big)
\]
given by $n\mapsto\big(X\mapsto X(n,a)\big)$. The unit $X\to r^* r_! X$ provides maps $X(n,a)\to(r^*r_! X)(n,a)$, and thus a comparison in $\An$
\[\tag{$*$}
\varinjlim_{n\geq0} X(n,a)\to (r_!X)(a)
\]
functorial in $X$, which we claim is an equivalence. Both sides preserve colimits in $X$, so we may check on representables $X=\yo(m,x)$. On the right we obtain $\yo(x)(a)=\Map(a,x)$, and the left-hand sequence is essentially constant at $\Map(a,x)$ once $n>m$, so $(*)$ is an equivalence.

(1) If $Z\in\PSh(N_\hc(A))$, the counit $r_!r^*Z\to Z$ evaluated at $a$ is the canonical equivalence
\[
\varinjlim_{n\geq0}Z(a)\to Z(a),
\]
as the transition maps are identities. Thus $r^*$ is fully faithful. Note that $r_!$ preserves finite limits, since this is checked pointwise in the target variable $a\in N_\hc(A)$, as well as $(*)$ and the commutation of finite limits and filtered colimits in $\An$. Thus $r_!$ is a left exact localization.

(2) It remains to show that $r_!$ is generated by monomorphisms. The $r_!$-local presheaves are those for which $X(n,a)\isoto\varinjlim_m X(m,a)$ for every $a$ and $n$, i.e. the presheaves which invert $(n+1,a)\to(n,a)$ for all $n,a$. Let $S\subset\yo(n+1,a)$ be the sieve consisting of all maps to $(n+1,a)$ from degrees $\geq n+2$ (closure under homotopy and precomposition is automatic). Form the diagram
% https://q.uiver.app/#q=WzAsMyxbMCwxLCJcXHlvKG4rMSxhKSJdLFsxLDEsIlxceW8obixhKSJdLFswLDAsIlMiXSxbMCwxXSxbMiwwLCIiLDAseyJzdHlsZSI6eyJ0YWlsIjp7Im5hbWUiOiJob29rIiwic2lkZSI6InRvcCJ9fX1dLFsyLDEsIiIsMix7InN0eWxlIjp7InRhaWwiOnsibmFtZSI6Imhvb2siLCJzaWRlIjoidG9wIn0sImJvZHkiOnsibmFtZSI6ImRhc2hlZCJ9fX1dXQ==
\[\begin{tikzcd}[sep=scriptsize]
	S & \\
	{\yo(n+1,a)} & {\yo(n,a)}
	\arrow[hook, from=1-1, to=2-1]
	\arrow[dashed, hook, from=1-1, to=2-2]
	\arrow[from=2-1, to=2-2]
\end{tikzcd}\] 
and note that $S\to\yo(n,a)$ is still a monomorphism, since postcomposition with $(n+1,a)\to(n,a)$ induces the identity on mapping spaces from sources of degree $\geq n+2$. If $\Map(-,X)$ inverts the two legs of the triangle, then it inverts the lower map. Conversely, if it inverts every such lower map, then we know $X\simeq r^*Z$, so by adjunction we may show that $r_!$ inverts the left-hand (or right-hand) leg. But $S\mono \yo(n+1,a)$ gives an equivalence evaluated on $(m,x)$ for every $m>n+1$, so the colimit formula for $r_!$ proves the claim.
\end{proof}
\end{proposition}

We conclude by giving a final general result for colimits of \inftycats (in $\Cat_\infty$). We will use it multiple times in the next section to obtain topological flat covers via approximation by filtered colimits.

\begin{lemma}\label{lem:topological unstraightening}
Let $I$ be a small nonempty poset with joins, $\scr{D}\lbl\colon I\to\Cat_\infty$ a diagram, and write $\scr{C}\coloneqq\Uns_{\cart}(\scr{D}\lbl)\to I^\op$ for its cartesian unstraightening. Then the canonical functor $q\colon\scr{C}\to\varinjlim_i\scr{D}_i$ is a topological flat cover. 
\end{lemma}
Here, the canonical map is obtained from the functor $\scr{C}\to I^\op\times\varinjlim_i\scr{D}_i$ which is the unstraightening of the colimit cocone. 
\begin{proof}[Proof (of \cref{lem:topological unstraightening})]
First of all, recall that the functor $q\colon\scr{C}\to\varinjlim_i\scr{D}_i$ already presents the (not necessarily reflective) localization
\[
\scr{C}[\{\text{cart}\}^{-1}]\isoto\varinjlim_{i\in I}\scr{D}_i
\]
of $\scr{C}$ at its cartesian edges (\cite[Corollary 3.3.4.3]{HTT}, see also \cite[Remark 1.3.4.2]{HA}). The universal property shows that restriction along $q$ induces a fully faithful inclusion
\[
q^*\colon\PSh(\varinjlim_{i\in I}\scr{D}_i)\to\PSh(\scr{C})
\]
whose image consists of presheaves $X$ inverting the cartesian edges of $\scr{C}$. In particular $q_!$ is a reflective localization with $q_!$-local objects being these presheaves. 

We define a basis for a Grothendieck topology on $\scr{C}$ as follows: For each $i\leq j$ and $x\in\scr{D}_i$, we declare the singleton $\{(j,\scr{D}_{ij}(x))\to(i,x)\}$ (corresponding to the identity) to be a basic covering family; so, these consist up to equivalence of cartesian arrows. It is clear that this collection contains identities and is closed under composition, so it remains to check stability under pullbacks. If $i\leq k$, we claim that the canonical square in $\scr{C}$
% https://q.uiver.app/#q=WzAsNCxbMSwxLCIoaSx4KSJdLFswLDEsIihqLFxcc2Nye0R9X3tpan0oeCkpIl0sWzEsMCwiKGsseikiXSxbMCwwLCIoalxcdmVlIGssXFxzY3J7RH1fe2ksalxcdmVlIGt9KHopKSJdLFszLDJdLFsyLDBdLFszLDFdLFsxLDBdLFszLDAsIiIsMSx7InN0eWxlIjp7Im5hbWUiOiJjb3JuZXIifX1dXQ==
\[\begin{tikzcd}
	{(j\vee k,\scr{D}_{k,j\vee k}(z))} & {(k,z)} \\
	{(j,\scr{D}_{ij}(x))} & {(i,x)}
	\arrow[from=1-1, to=1-2]
	\arrow[from=1-1, to=2-1]
	\arrow["\lrcorner"{anchor=center, pos=0.125}, draw=none, from=1-1, to=2-2]
	\arrow[from=1-2, to=2-2]
	\arrow[from=2-1, to=2-2]
\end{tikzcd}\]
is cartesian. Indeed, apply $\Map_{\scr{C}}\big((\ell,w),-\big)$: If $\ell\ngeq j\lor k$ then the upper left anima, as well as either the bottom left or upper right one, is empty. If $\ell\geq j\lor k$, then both horizontal maps become equivalences. This completes stability under pullback.

To conclude, note that the unique map in each basic covering family is a monomorphism: taking $(k,z)=(j,\scr{D}_{ij}(x))$ in the square above and noting that $j\vee j=j$ shows that its diagonal is an equivalence. It follows that the covering sieves of the generated topology are precisely those sieves containing $\yo$ applied to the basic cover maps. Thus the sheaf condition is inversion of the cartesian edges. It follows that $q_!$ is identified with sheafification and $q$ is a topological flat cover.   
\end{proof}

\subsection{Finite presentation of presheaves}\label{subsec:finite presentation of presheaves}
The main result proved in this section is the finite presentation lemma:
\begin{theorem}[finite presentation lemma]\label{thm:finite presentation lemma}
Let $\scr{A}$ be a small \inftycat and $f$ be a morphism in $\PSh(\scr{A})$. There exists a topological flat cover $p\colon\scr{C}\to\scr{A}$ and a morphism $\wt{f}$ in $\PSh^\fin(\scr{C})$ such that $p_!(\wt{f})\simeq f$.
\end{theorem}

We will deduce this result, as well as another generalized approximation theorem, from the following more general theorem, which we believe may be of independent interest in the general theory.

\begin{proposition}\label{prop:generalized finite presentation}
Let $\scr{A}$ be a small \inftycat. There exists a topological flat cover $\scr{C}\to\scr{A}$ in which $\scr{C}$ has finite mapping anima.
\end{proposition}

\begin{remark}\label{rmk:Asharp motivation}
In the proof, we will use the following property of $A^\sharp$ which need not hold for $A$: Any finite collection of simplices within mapping objects of $A^\sharp$ is contained in a finite simplicial subcategory of $A^\sharp$. Indeed, there are finitely many objects $(d_1,x_1),\dots,(d_n,x_n)$ involved, which we order by $d_1\leq \cdots\leq d_n$, and for $d_i>d_j$ let $K_{i,j}\subset A(x_i,x_j)$ be the simplicial subset generated by any selected simplices in the mapping object between $(d_i,x_i)$ and $(d_j,x_j)$. It remains only to close under composition: We take the finite simplicial subsets generated by all images of the compositions
\[
K_{i_2,i_1}\times\cdots\times K_{i_{k-1},i_{k-2}}\times K_{i_k,i_{k-1}}\to A(x_{i_k},x_{i_1})
\]
for every subsequence with $d_{i_1}<\cdots<d_{i_{k}}$. By construction of $A^\sharp$, the resulting collection of mapping objects \textit{is} closed under composition, and we obtain a finite simplicial subcategory.   
\end{remark}

\begin{proof}[Proof (of \cref{prop:generalized finite presentation})]
By rigidification, choose a small locally Kan simplicial category $A$ with $\scr{A}\simeq N_\hc(A)$. Let $I$ be the (small) poset of all finite simplicial subcategories of $A^\sharp$, ordered by inclusion. Due to \cref{rmk:Asharp motivation}, $I$ has the following properties:

$I$ is a poset with binary joins: given two finite simplicial subcategories $A_1,A_2\in I$, we may choose the smallest finite simplicial subcategory containing the finitely many objects of both $A_1$ and $A_2$, as well as the finitely many non-degenerate simplices in all of their mapping objects. Moreover $\varnothing\in I$, and every simplex of every mapping object is contained in some element of $I$. We deduce that $A^\sharp=\varinjlim_{A'\in I}A'$ in $\bfCat_\Delta$.

Now apply $\Ex^\infty$: since it preserves inclusions and filtered colimits, we obtain a simplicial equivalence
\[
A^\sharp\isoto\Ex^\infty A^\sharp=\varinjlim_{A'\in I}\Ex^\infty(A').
\]
In particular $N_\hc\big(\Ex^\infty A^\sharp\big)$, which is equivalent to $N_\hc(A^\sharp)$, is the strict filtered colimit of $\scr{D}_i=N_\hc\big(\Ex^\infty(A')\big)$. Since each $\Ex^\infty(A')$ is locally Kan, its coherent nerve is an \inftycat. This is a homotopy colimit in the Joyal model structure, and therefore presents a colimit in $\Cat_\infty$ (\cite[Corollary 9.1.6.3]{kerodon}). Note that each mapping anima of each $\scr{D}_i$ admits a weak homotopy equivalence from a finite simplicial set, and thus $\scr{D}_i$ has finite mapping anima. 

Finally, \cref{lem:topological unstraightening} provides a topological flat cover $\scr{C}\to N_\hc(A^\sharp)$, where $\scr{C}\to I^\op$ is the cartesian unstraightening of the diagram $\scr{D}\lbl$. Because $I$ is a poset, the standard description of mapping anima under unstraightening shows that all mapping anima of $\scr{C}$ are either empty or equivalent to some mapping anima of $\scr{D}_i$ for some $i$. We conclude by composing with the topological flat cover $N_\hc(A^\sharp)\to N_\hc(A)$ of \cref{prop:unraveling of A}.
\end{proof}

\begin{theorem}\label{thm:super general finite presentation}
Let $\scr{A}$ be a small \inftycat and $\scr{K}$ a small \inftycat with finite mapping anima. For any $X\in\PSh(\scr{K}\times\scr{A})$, there is a topological flat cover $p\colon\scr{C}\to\scr{A}$ and $\wt{X}\in\PSh^\fin(\scr{K}\times\scr{C})$ such that $(\id_{\scr{K}}\times p)_!(\wt{X})\simeq X$. Moreover, we may take $\scr{C}$ to have finite mapping anima. 
\begin{proof}
First, by \cref{prop:generalized finite presentation} take a topological flat cover $\scr{C}\to\scr{A}$ where $\scr{C}$ has finite mapping anima. As $\scr{K}\times\scr{C}\to\scr{K}\times\scr{A}$ is still a topological flat cover (e.g. \cref{lem:structure of top flat covers}), left extending the pullback of $X$ recovers $X$ itself, so we may replace $\scr{A}$ by $\scr{C}$ and assume that $\scr{A}$ has finite mapping anima. Thus so too does $\scr{K}\times\scr{A}$.

Next let us recall how to write the presheaf $X$ as a filtered colimit of finite presheaves. Note since $\scr{K}\times\scr{A}$ has finite mapping anima, a finite presheaf necessarily lies in $\PSh^\fin(\scr{K}\times\scr{A})$ as this subcategory is closed under finite colimits. Explicitly, let $q\colon E\to\scr{K}\times\scr{A}$ be the right fibration classifying $X$. Letting $I$ be the poset of finite simplicial subsets of $E$, we note that $I$ is nonempty and has joins. By the Yoneda (density) lemma, we have
\begin{align*}
	X &\simeq\varinjlim_{e\in E}\yo(q(e)) \simeq \varinjlim_{E'\in I}\varinjlim_{e\in E'}\yo(q(e))\coloneqq\varinjlim_{E'\in I}X_{E'}
\end{align*}
where $X_{E'}=\varinjlim_{e\in E'}(\yo(q(e)))$. As explained, $X_{E'}\in\PSh^{\fin}(\scr{K}\times\scr{A})$. 

Consider the constant diagram $I\to\Cat_\infty$ with value $\scr{A}$. Since $\varnothing\in I$ is initial, $I$ is weakly contractible and the colimit is simply $\scr{A}$. Unstraightening a constant diagram produces $\scr{C}\coloneqq\scr{A}\times I^\op$, and \cref{lem:topological unstraightening} gives that $p\colon\scr{C}\to\scr{A}$ is a topological flat cover. To conclude, currying provides the (finite-valued) presheaf $\wt{X}$ on $\scr{K}\times\scr{C}$ given by $(k,x,E')\mapsto X_{E'}(k,x)$. For each $k\in\scr{K}$, left Kan extension along a projection is the colimit
\[
p_!(\wt{X}(k,-))\simeq\varinjlim_{E'\in I}X_{E'}(k)\simeq X(k),
\]
so we conclude that $(\id\times p)_!(\wt{X})\simeq X$.
\end{proof}
\end{theorem}

We deduce immediately the original form of the finite presentation lemma:

\begin{proof}[Proof (of \cref{thm:finite presentation lemma})]
Let $f\colon X\to Y$ be a morphism of presheaves over $\scr{A}$, which may by currying be regarded as a presheaf over $\scr{A}\times[1]^\op$. \Cref{thm:super general finite presentation} gives a topological flat cover $p\colon\scr{C}\to\scr{A}$ and a presheaf $\wt{f}\in\PSh^\fin(\scr{C}\times[1]^\op)$ such that $(p\times\id)_!\wt{f}\simeq f$. Uncurrying, this is a morphism $\wt{f}$ in $\PSh(\scr{C})$ with $p_!\wt{f}\simeq f$, and whose source and target are finite anima at all objects of $\scr{C}$.
\end{proof}

\begin{remark}
We observe that \cref{thm:super general finite presentation} does require some assumption on the \inftycat $\scr{K}$. Indeed, take $\scr{A}=*$ and $X=\yo(k)$. The result gives $\wt{X}$ satisfying $\yo(k)\simeq\varinjlim_{x\in\scr{C}^\op}\wt{X}(-,x)$, and since $\pi_0$ preserves colimits the identity component of $\yo(k)(k)$ comes from some $\wt{X}(k,x)$. This implies that $\yo(k)$ is a retract of some $\wt{X}(-,x)$, i.e. the mapping anima of $\scr{K}$ must be compact. We are unaware of an example of $\scr{K}$ with compact but non-finite mapping anima which fails the theorem.
\end{remark}

\section{Representation theorem for \texorpdfstring{$\infty$}{infinity}-topoi}\label{sec:main theorem}

In this section, we prove the main theorem of this paper:
\begin{theorem}[\cref{introthm:main theorem}]\label{thm:main theorem}
Let $\scr{X}$ be an \inftytopos. Then there exists a small site $(\scr{C},J)$ and an equivalence of \inftycats $\scr{X}\simeq\Shv(\scr{C},J)$.
\end{theorem}
First, we will define the level site $\Lev(F\lbl)$ associated to a sequence of presheaf categories in $\Pr^L$, and demonstrate that its category of sheaves agrees with the $\Pr^L$-colimit. Next, we prove \cref{thm:main theorem} assuming a technical lemma; this is done using a standard cofinality argument applied to a sequential $\Pr^L$-colimit, described via the level site construction. Finally, we prove the lemma with a second application of level sites, this time relying on the universal splitting result of \cref{subsec:universal splitting families}.

\subsection{The level site construction}\label{subsec:level site}

Here are the essential properties of the construction we wish to study in this section. 

\begin{construction}\label{constr:level site construction}
Let $(\scr{C}_i)_i=\big(\scr{C}_0,\scr{C}_1,\dots\big)$ be a sequence of small \inftycats equipped with colimit-preserving functors
\[
\PSh(\scr{C}_0)\xrightarrow{F_0}\PSh(\scr{C}_1)\xrightarrow{F_1}\PSh(\scr{C}_2)\xrightarrow{F_2}\dots
\]
between presheaf topoi. There is a canonical \inftycat $\Lev(F\lbl)$ with the following properties: 
\begin{enumerate}
\item The objects of $\Lev(F\lbl)$ are pairs $(n,x)$ where $n\in\Z_{\geq0}$ and $x$ is an object of $\scr{C}_n$.
\item The mapping anima are characterized by canonical equivalences
\[
\Map_{\Lev(F\lbl)}\big((m,x),(n,y)\big)\simeq\begin{cases}
\varnothing & m< n \\
\Map_{\scr{C}_n}(x,y) & m=n \\
\big(F_{m-1}\cdots F_n\yo_{\scr{C}_n}(y)\big)(x) & m>n
\end{cases}
\]
for all objects $(m,x),(n,y)$ of $\Lev(F\lbl)$.
\end{enumerate}
More precisely, there are fully faithful inclusions $j_n\colon\scr{C}_n\to\Lev(F\lbl)$ for $n\geq0$, which are jointly essentially surjective, and for which the diagrams
% https://q.uiver.app/#q=WzAsNSxbMCwwLCJcXHNjcntDfV9tXlxcb3BcXHRpbWVzXFxzY3J7Q31fbiJdLFszLDAsIlxcTGV2KEZcXGxibCleXFxvcFxcdGltZXNcXExldihGXFxsYmwpIl0sWzMsMSwiXFxBbiJdLFswLDEsIlxcc2Nye0N9Xlxcb3BfbVxcdGltZXNcXFBTaChcXHNjcntDfV9uKSJdLFsyLDEsIlxcc2Nye0N9X21eXFxvcFxcdGltZXNcXFBTaChcXHNjcntDfV9tKSJdLFsxLDIsIlxcTWFwX3tcXExldihGXFxsYmwpfSJdLFswLDEsImpfbV5cXG9wXFx0aW1lcyBqX24iXSxbMCwzLCJcXGlkXFx0aW1lc1xceW9fe1xcc2Nye0N9X259IiwyLHsic3R5bGUiOnsidGFpbCI6eyJuYW1lIjoiaG9vayIsInNpZGUiOiJ0b3AifX19XSxbNCwyLCJcXGV2Il0sWzMsNCwiXFxpZFxcdGltZXMoRl97bS0xfVxcY2RvdHMgRl9uKSJdXQ==
\[\begin{tikzcd}
	{\scr{C}_m^\op\times\scr{C}_n} &&& {\Lev(F\lbl)^\op\times\Lev(F\lbl)} \\
	{\scr{C}^\op_m\times\PSh(\scr{C}_n)} && {\scr{C}_m^\op\times\PSh(\scr{C}_m)} & \An
	\arrow["{j_m^\op\times j_n}", from=1-1, to=1-4]
	\arrow["{\id\times\yo_{\scr{C}_n}}"', hook, from=1-1, to=2-1]
	\arrow["{\Map_{\Lev(F\lbl)}}", from=1-4, to=2-4]
	\arrow["{\id\times(F_{m-1}\cdots F_n)}", from=2-1, to=2-3]
	\arrow["\ev", from=2-3, to=2-4]
\end{tikzcd}\]
are canonically homotopy-commutative ($m\geq n$).
\end{construction}
Observe that due to extension-by-colimits, we could equivalently describe $\Lev(F\lbl)$ using arbitrary functors $f_i\colon\scr{C}_i\to\PSh(\scr{C}_{i+1})$ and taking $F_i\coloneqq f_{i,!}$. Formally, we construct this as a simple application of cocartesian unstraightening.

\begin{proposition}\label{prop:existence of level site}
Given a sequence $F\lbl=(F_i)_i$ of colimit-preserving functors as above, the category $\Lev(F\lbl)$ of \cref{constr:level site construction} exists and is functorial in the sequence $F\lbl$.
\begin{proof}
Provided that $\Lev(F\lbl)$ admits a description as in \cref{constr:level site construction}, it is clear that $\Lev(F\lbl)$ is essentially small because its mapping spaces factor through $\An$ and the $\scr{C}_i$ are all small.

Extend the sequence $F\lbl$ to the data of a functor $\Z_{\geq0}\to\wh{\Cat}_\infty$ via ordinary composition of functors (which is done functorially in $F\lbl$), and pass to opposites to obtain a diagram $\scr{P}\lbl\colon\Z_{\geq0}\to\wh{\Cat}_\infty$ of large \inftycats, where $\scr{P}_n=\PSh(\scr{C}_n)^\op$. Unstraightening this, we get a cocartesian fibration with specified fibers
\[
\Uns(\scr{P}\lbl)\to\Z_{\geq0}\qquad\Uns(\scr{P}\lbl)_n\simeq\PSh(\scr{C}_n)^\op
\]
over $\Z_{\geq0}$. In particular, we have fully faithful functors
\[
j_n\colon\scr{C}_n\xrightarrow{\yo_{\scr{C}_n}}\PSh(\scr{C}_n)\mono\Uns(\scr{P}\lbl)^\op,
\]
and we define $\Lev(F\lbl)\subset\Uns(\scr{P}\lbl)^\op$ as the full subcategory spanned by the image of $\{j_n:n=0,1,\dots\}$. Hence $\Lev(F\lbl)$ has the desired objects, is equipped with $j_n\colon\scr{C}_n\mono\Lev(F\lbl)$, and the projection $\Lev(F\lbl)\to\Z_{\geq0}^\op$ identifying $\Lev(F\lbl)_n\simeq\scr{C}_n$.

The mapping anima are given by cocartesian transport. There are no maps $m\to n$ in $\Z_{\geq0}^\op$ ($m<n$), providing the corresponding property for $\Lev(F\lbl)$. Whenever $m\geq n$, transport gives the formula
\begin{align*}
\Map_{\Lev(F\lbl)}\!\big((m,x),(n,y)\big) &= \Map_{\Uns(\scr{P}\lbl)^\op}\!\big((m,x),(n,y)\big) \\
&\simeq\Map_{\PSh(\scr{C}_m)}\!\big(\yo_{\scr{C}_m}(x), \scr{P}_{n\to m}(\yo_{\scr{C}_n}(y)) \big) \\
&\simeq \big(F_{m-1}\cdots F_n\yo_{\scr{C}_n}(y)\big)(x)
\end{align*}
for maps over $m\to n$ in $\Z_{\geq0}^\op$, by the Yoneda lemma.
\end{proof}
\end{proposition}

\begin{remark}[lax functoriality]\label{rmk:lax functoriality of level category}
A priori, the functoriality referred to in the result above is with respect to natural transformations in $\Fun(\Z_{\geq0},\wh{\Cat}_\infty)$ between sequences, subject to the requirement that the components preserve representables. But, we also have functoriality in all \textit{lax} natural transformations whose components $H_n$ preserve representables. 

Indeed, by definition this is simply a functor $\Uns(\scr{P}\lbl)\to\Uns(\scr{P}'\lbl)$ over $\Z_{\geq0}$, and our assumption about representables ensures that it restricts to $\Lev(F\lbl)\to\Lev(F\lbl')$. Concretely, write $H_n\colon\PSh(\scr{C}_n)\to\PSh(\scr{C}_n')$ for the components with comparison maps $H_{n+1}F_n\to F_n' H_n$. The induced functor on level categories sends $(m,x)\mapsto(m,H_m(x))$ (where $H_m(x)$ denotes the object representing $H_m(\yo(x))$), and induces
\[
\big(F_{m-1}\cdots F_n\yo(y)\big)(x)\to \big(F'_{m-1}\cdots F'_n H_n(\yo(y))\big)(H_m(x))
\]
by intertwining on $\Map_{\Lev(F\lbl)}((m,x),(n,y))$ when $m\geq n$.
\end{remark}

\begin{example}\label{ex:level category associated to id}
Here is the level category construction in the simplest case. Consider the identity sequence:
\[
\PSh(\scr{C})\xrightarrow{\id}\PSh(\scr{C})\xrightarrow{\id}\cdots
\] 
We claim the associated level category is just $\Z_{\geq0}^\op\times\scr{C}$. Indeed, note that the inclusion $j_0\colon\scr{C}\to\Lev(\id)$ satisfies the formula
\[
\Map_{\Lev(\id)}\big((m,x),j_0(y)\big)\simeq\Map_{\scr{C}}(x,y)
\]
naturally in $y$, so $j_0$ has a left adjoint $j_0^\flat\colon\Lev(\id)\to\scr{C}$ sending $(m,x)\mapsto x$. It is now easy to check that the induced map to $\Z_{\geq0}^\op\times\scr{C}$ given by pairing with $\Lev(\id)\to\Z^\op_{\geq0}$ is an equivalence, using our explicit description of the mapping anima in $\Lev(\id)$.
\end{example}

\begin{remark}\label{rmk:description of free extensions}
In the level category associated to $F\lbl$, we have an explicit description of the left Kan extensions
\[
j_{n,!}\colon\PSh(\scr{C}_n)\rightleftarrows\PSh(\Lev(F\lbl)): j_n^*.
\]
Indeed, $j_{n,!}$ is extended by colimits from $\scr{C}_n\to \Lev(F\lbl)\mono\PSh(\Lev(F\lbl))$, so that $j_{n,!}\yo_{\scr{C}_n}(x)=\yo_{\Lev(F\lbl)}(n,x)$. Therefore for every $m\in\Z_{\geq0}$ we have
\[
j_m^*\big(j_{n,!}\yo_{\scr{C}_n}(x)\big) \simeq\begin{cases}
    \varnothing & m<n \\
    \yo_{\scr{C}_n}(x) & m=n \\
    F_{m-1}\cdots F_n\yo_{\scr{C}_n}(x) & m>n
\end{cases}
\]
and extending by colimits to all of $\PSh(\scr{C}_n)$ gives 
\[
j_m^* j_{n,!}\simeq\begin{cases}
    \varnothing & m<n \\ \id & m=n \\ F_{m-1}\cdots F_n & m> n
\end{cases}
\]
as functors $\PSh(\scr{C}_n)\to\PSh(\scr{C}_m)$. Note that since monomorphisms are detected level-wise, this implies that if (and only if) the $\{F_i\}$ preserve monomorphisms, then so too do all the $j_{n,!}$. If $W$ is a presheaf, we will also write $W_m\coloneqq j_m^*W$.
\end{remark}
As a consequence of this we have $F_n\yo(x)\simeq j_{n+1}^*j_{n,!}\yo(x)\simeq j^*_{n+1}\yo(n,x)$, and therefore a counit map
\begin{equation}\label{eq:generating strictly-later sieves}
j_{n+1,!}F_n\yo_{\scr{C}_n}(x)\simeq j_{n+1,!}j_{n+1}^*\yo_{\Lev(F\lbl)}(n,x)\to \yo_{\Lev(F\lbl)}(n,x).
\end{equation}
This is a monomorphism of presheaves: on levels $m<n+1$ the left-hand side is initial, and for $m\geq n+1$ it is an equivalence. Thus we obtain a sieve on $(n,x)$, and it contains a morphism $(m,x')\to(n,x)$ if and only if $m>n$.
\begin{definition}
Let $F\lbl$ be a sequence of colimit-preserving functors as above. The \defn{level site} $(\Lev(F\lbl),J_>)$ associated to $F\lbl$ is the small \inftycat $\Lev(F\lbl)$ equipped with the Grothendieck topology $J_>$ generated by all sieves of the form \cref{eq:generating strictly-later sieves} for various $n$ and $x\in\scr{C}_n$.
\end{definition}
\begin{lemma}\label{lem:structure of strictly-later sheaves}
Let $X\in\PSh(\Lev(F\lbl))$. The following conditions are equivalent:
\begin{enumerate}[label=(\roman*)]
\item $X\in\Shv(\Lev(F\lbl),J_>)$.
\item $X$ inverts the sieves $j_{n+1,!}F_n\yo(x)\to\yo(n,x)$ for all $n$ and $x\in\scr{C}_n$.
\item The canonical map $X_n\to F_n^R X_{n+1}$ is an equivalence for all $n\geq0$.
\end{enumerate}
\end{lemma}
Here, we are writing $F_n^R$ for the right adjoint of the colimit-preserving functor $F_n\colon\PSh(\scr{C}_n)\to\PSh(\scr{C}_{n+1})$. Recall that it is given explicitly by the formula
\[
F_n^R(Y)(x)\simeq\Map_{\PSh(\scr{C}_{n+1})}\big(F_n(\yo(x)),Y\big),
\]
by the Yoneda lemma. The morphism of (iii) is the map adjoint to $F_n j_n^*X\to j_{n+1}^*X$, which is just $j^*_{n+1}$ applied to the counit $j_{n,!}j_n^* X\to X$.

\begin{proof}[Proof (of \cref{lem:structure of strictly-later sheaves})]
That $(ii)\Leftrightarrow(iii)$ is by definition: Inverting the sieves means
\begin{align*}
    \Map(\yo(n,x),X)\to\Map(j_{n+1,!}F_n\yo(x),X)&\simeq\Map(\yo(x),F_n^Rj_{n+1}^*X)
\end{align*}
is an equivalence, and under $\Map(\yo(n,x),X)\simeq\Map(\yo(x),j_n^*X)$ the statement is obvious. It remains to show that $J_{>}$-descent follows from inverting the generating sieves. For this it suffices to make the following observation: If we add the maximal sieves $\yo(n,x)$ to the generating collection of sieves in $J_{>}$, it becomes closed under pullback.\footnote{\label{fn:quasitopology}It is well-known (and elementary to see) that for a topology generated by a family of sieves closed under pullback, descent can be tested on the generating family. This is written out e.g. in Hoyois' answer at \cite{hoyois-mo-428343}, where such a family is called a `quasi-topology'.} Given a map $f\colon(m,x')\to(n,x)$, the pullback sieve $f^*(j_{n+1,!}F_n\yo(x))$ on $(m,x')$ contains a map $(l,x'')\to(m,x')$ if and only if $(l,x'')\to(n,x)$ satisfies $l>n$. Therefore, the pullback is the maximal sieve if $m>n$, or the corresponding generating sieve at $x'$ if $m=n$. 
\end{proof}
In what follows, we write 
\[
s_{>}\colon\PSh(\Lev(F\lbl))\rightleftarrows\Shv(\Lev(F\lbl),J_>)
\]
for sheafification in the $J_>$ topology, and $i_n\coloneqq s_{>}j_{n,!}$. Consider the natural transformation $j_{n+1,!}F_n\to j_{n,!}$. Applying $s_{>}$ to this gives an equivalence $i_{n+1}F_n\isoto i_n$, because on representables the comparison $j_{n+1,!}F_n\to j_{n,!}$ is the generating sieve, and both sides preserve colimits. For each presheaf $W$, this provides transition maps
\[
i_n W_n\simeq i_{n+1}F_nW_n\to i_{n+1}W_{n+1}
\]
which are functorial in $W$ by choosing a functorial inverse. This gives a concrete formula for sheafification:
\begin{lemma}\label{lem:colim presentation of a level presheaf}
For each $W\in\PSh(\Lev(F\lbl))$, the canonical map
\[
\varinjlim_{n\geq0} i_n W_n\to s_{>}W
\]
is an equivalence in $\Shv(\Lev(F\lbl),J_>)$.
\begin{proof}
The natural map is induced by sheafifying the counits $j_{n,!}W_n\to W$, and is functorial in $W$. Both sides preserve colimits, so we are reduced to the case that $W=\yo(m,x)$ for $x\in\scr{C}_m$. But once $n\geq m$, the system is essentially constant, because $F_nj_{n}^*\yo(m,x)\to j_{n+1}^*\yo(m,x)$ is the canonical identification
\[
F_n\big(F_{n-1}\cdots F_m\yo(x)\big)\simeq F_n\cdots F_m\yo(x).
\]
On the other hand, the $m$th map in the cocone to $s_{>}W$ is given by sheafifying the equivalence $j_{m,!}\yo(x)\isoto\yo(m,x)$ so we conclude.
\end{proof}
\end{lemma}
\begin{corollary}\label{cor:colimit in presentable categories}
The functors $i_n\colon\PSh(\scr{C}_n)\to\Sh(\Lev(F\lbl),J_>)$ exhibit the colimit
\[
\varinjlim_{n\geq0}\Big(\PSh(\scr{C}_0)\xrightarrow{F_0}\PSh(\scr{C}_1)\xrightarrow{F_1}\cdots\Big)\simeq\Sh\big(\Lev(F\lbl),J_>\big)
\]
in the \inftycat $\Pr^L$.
\begin{proof}
We can compute colimits in $\Pr^L\simeq(\Pr^R)^\op$ by passing to limits of right adjoints, since $\Pr^R\mono\wh{\Cat}_\infty$ preserves limits \cite[§5.5.3]{HTT}. Thus we must show the map 
\[
\Shv(\Lev(F\lbl),J_>)\to\varprojlim_{n\in\N^\op}\Big(\cdots\xrightarrow{F_1^R}\PSh(\scr{C}_1)\xrightarrow{F_0^R}\PSh(\scr{C}_0)\Big)
\]
induced by the functors $j^*_n$ (since $i_n\dashv j^*_n$ on sheaves) is an equivalence in $\wh{\Cat}_\infty$. The induced functor on mapping anima is precisely
\begin{align*}
    \Map_{\Shv(\Lev(F\lbl),J_>)}(X,Y) &\simeq\Map_{\Shv(\Lev(F\lbl),J_>)}(\varinjlim_{n\geq0}i_n X_n,Y) \\
    &\simeq\varprojlim_{n\in\N^\op}\Map_{\Shv(\Lev(F\lbl),J_>)}(i_n X_n,Y) \\
    &\simeq\varprojlim_{n\in\N^\op}\Map_{\PSh(\scr{C}_n)}(X_n,Y_n),
\end{align*}
where the first equivalence is \cref{lem:colim presentation of a level presheaf}. It remains to show essential surjectivity. Take a sequence $W_n\in\PSh(\scr{C}_n)$ of presheaves equipped with equivalences $W_n\simeq F^R_n W_{n+1}$; we wish to find a sheaf $W\in\Shv(\Lev(F\lbl),J_{>})$ with $j_n^*W\simeq W_n$ compatibly. 

First write $\Lev_{\leq N}(F\lbl)$ for the full subcategory of $\Lev(F\lbl)$ lying over the interval $\{0,\dots,N\}\subset\Z_{\geq0}^\op$. Since $\varinjlim_N\Lev_{\leq N}(F\lbl)\simeq\Lev(F\lbl)$, the corresponding equivalence
\[
\PSh(\Lev(F\lbl))\simeq\varprojlim_N\PSh\big(\Lev_{\leq N}(F\lbl)\big)
\]
ensures that it is enough to find a compatible system of presheaves over each $\Lev_{\leq N}(F\lbl)$, whose restriction to the $N$-fiber $\scr{C}_N$ coincides with $W_N$. Indeed, let $k_N\colon\scr{C}_N\mono\Lev_{\leq N}(F\lbl)$ be the fiber inclusion, and simply consider the right Kan extension $k_{N,*}W_N$. This already satisfies $k_N^* k_{N,*}W_N\simeq W_N$ because $k_N$ is fully faithful. 

Finally, compatibility of the $\leq N+1$ extension with the $\leq N$ extension is checked as follows: for $t\in\Lev_{\leq N}(F\lbl)$, we have
\begin{align*}
    (k_{N+1,*}W_{N+1})(t) &\simeq \Map_{\PSh(\scr{C}_{N+1})}(\yo(t)_{N+1},W_{N+1}) \\
    &\simeq\Map_{\PSh(\scr{C}_N)}(\yo(t)_{N},F_N^R W_{N+1}) \\
    &\simeq\Map_{\PSh(\scr{C}_N)}(\yo(t)_N,W_N) \\
    &\simeq(k_{N,*}W_N)(t).
\end{align*}
Here, in the second line we used the equivalence $F_N(\yo(t)_N)\isoto\yo(t)_{N+1}$, noting that $t$ is in degree $<N+1$. In the third line we have used the given equivalence $W_N\simeq F_N^RW_{N+1}$, so that naturality in $t$ provides the structural equivalences to obtain the glued presheaf. By \cref{lem:structure of strictly-later sheaves}(iii), this also implies $W$ is a sheaf.
\end{proof}
\end{corollary}

We can now state and prove the main result of this section. In particular, we show that taking the sequential colimit of a tower of left exact accessible localizations remains a left exact accessible localization. 
\begin{theorem}\label{thm:localization colimit formula}
Let $\scr{X}$ be an \inftytopos, and consider a tower of left exact accessible localizations $L_n\colon\PSh(\scr{C}_n)\to\scr{X}$ of the form
% https://q.uiver.app/#q=WzAsNSxbMCwwLCJcXFBTaChcXHNjcntDfV8wKSJdLFsxLDAsIlxcUFNoKFxcc2Nye0N9XzEpIl0sWzIsMCwiXFxQU2goXFxzY3J7Q31fMikiXSxbMCwxLCJcXHNjcntYfSJdLFszLDAsIlxcY2RvdHMiXSxbMCwzLCJMXzAiLDJdLFswLDEsIkZfMCJdLFsxLDIsIkZfMSJdLFsxLDMsIkxfMSIsMl0sWzIsMywiTF8yIiwyLHsiY3VydmUiOi0xfV0sWzIsNCwiRl8yIl0sWzQsMywiIiwyLHsiY3VydmUiOi0yfV1d
\[\begin{tikzcd}
	{\PSh(\scr{C}_0)} & {\PSh(\scr{C}_1)} & {\PSh(\scr{C}_2)} & \cdots \\
	{\scr{X}}
	\arrow["{F_0}", from=1-1, to=1-2]
	\arrow["{L_0}"', from=1-1, to=2-1]
	\arrow["{F_1}", from=1-2, to=1-3]
	\arrow["{L_1}"', from=1-2, to=2-1]
	\arrow["{F_2}", from=1-3, to=1-4]
	\arrow["{L_2}"', curve={height=-6pt}, from=1-3, to=2-1]
	\arrow[curve={height=-12pt}, from=1-4, to=2-1]
\end{tikzcd}\]
where the $\scr{C}_i$ are small \inftycats, the $F_i$ are colimit-preserving functors, and we are given equivalences $\theta_n\colon L_{n+1}\circ F_n\isoto L_n$. Then the map
\[
\wt{L}_\infty\colon\Shv(\Lev(F\lbl),J_{>})\to\scr{X}
\]
induced by \cref{cor:colimit in presentable categories} is a left exact accessible localization such that
\[
\wt{L}_\infty s_{>}(W)\simeq\varinjlim_{n\geq0}L_n(W_n)
\]
naturally in $W\in\PSh(\Lev(F\lbl))$.
\begin{proof}
First, \cref{cor:colimit in presentable categories} provides the map $\wt{L}_\infty$ in $\Pr^L$ exhibited by the maps $\{i_n\}$. In particular $\wt{L}_\infty$ preserves colimits, and applying it to the formula in \cref{lem:colim presentation of a level presheaf} we obtain
\begin{align*}
    \varinjlim_{n\geq0}\wt{L}_\infty i_n W_n\simeq\wt{L}_\infty s_{>}(W)
\end{align*}
naturally in $W$. As $\wt{L}_\infty i_n\simeq L_n$ this gives the explicit formula. Thus $\wt{L}_\infty(X)\simeq\varinjlim_n L_n(X_n)$ for a sheaf $X$, and it follows that $\wt{L}_\infty$ preserves finite limits (as filtered colimits commute with finite limits in $\scr{X}$).

It remains to show that the right adjoint $\wt{L}_\infty^R$ is fully faithful. Let $x\in\scr{X}$, and consider the sheaf $Z\coloneqq \wt{L}_\infty^R(x)$. We claim that the counit $\wt{L}_\infty Z\to x$ is an equivalence. Taking right adjoints of the aforementioned equivalence gives $j_n^*\wt{L}_\infty^R\simeq L_n^R$, meaning $Z_n\simeq L_n^R(x)$. By the formula above, 
\begin{align*}
    \wt{L}_\infty(Z) &\simeq \varinjlim_{n\geq0} L_n L_n^R(x)\isoto\varinjlim_{n\geq0} x\simeq x
\end{align*}
since each $L_n$ is a localization, which is precisely the counit described.
\end{proof}
\end{theorem}

\subsection{Every \texorpdfstring{$\infty$}{infinity}-topos is a sheaf topos}

Here we provide a proof of the main theorem assuming a technical but substantial result, which allows us to express a given \inftytopos $\scr{X}$ as a retract of a sheaf category. More precisely:
\begin{proposition}[retract lemma]\label{prop:compatible retract theorem}
Let $\scr{C}$ be a small \inftycat and $L\colon\PSh(\scr{C})\to\scr{X}$ a left exact accessible localization. There exists a homotopy-commutative diagram
% https://q.uiver.app/#q=WzAsNCxbMCwwLCJcXFBTaChcXHNjcntDfSkiXSxbMSwwLCJcXFBTaChcXHNjcntDfScpIl0sWzEsMSwiXFxTaHYoXFxzY3J7Q30nLEonKSJdLFswLDEsIlxcc2Nye1h9Il0sWzAsMSwicF4qIl0sWzEsMiwicyJdLFswLDMsIkwiLDJdLFszLDIsImgiXV0=
\[\begin{tikzcd}
	{\PSh(\scr{C})} & {\PSh(\scr{C}')} \\
	{\scr{X}} & {\Shv(\scr{C}',J')}
	\arrow["{p^*}", from=1-1, to=1-2]
	\arrow["L"', from=1-1, to=2-1]
	\arrow["s", from=1-2, to=2-2]
	\arrow["h", from=2-1, to=2-2]
\end{tikzcd}\]
with the following properties:
\begin{enumerate}
\item $(\scr{C}',J')$ is a small site and $p\colon\scr{C}'\to\scr{C}$ is a functor.
\item $h$ is a section of a left exact localization $q\colon\Shv(\scr{C}',J')\to\scr{X}$.
\end{enumerate}
\end{proposition} 

These hypotheses ensure that we can iterate the construction and form a compatible localization tower, where we can apply the results of the previous section. To see this, take $L'=qs\colon\PSh(\scr{C}')\to\scr{X}$. Then $L'$ is a left exact localization which satisfies
\[
L' p^*\simeq qsp^*\simeq qhL\simeq L,
\]
producing a homotopy-commutative triangle involving the two localizations.

\begin{proof}[Proof (of \cref{thm:main theorem} assuming \cref{prop:compatible retract theorem})]
We inductively construct a sequence consisting for each $n$ of the following data:
\begin{enumerate}
\item Small sites $(\scr{C}_n,J_n)$ with sheafifications $s_n\colon\PSh(\scr{C}_n)\to\Shv(\scr{C}_n,J_n)$;
\item Left exact localizations $q_n\colon\Shv(\scr{C}_n,J_n)\to\scr{X}$ with a section $h_n$;
\item For $n\geq1$, functors $p_n\colon\scr{C}_{n}\to\scr{C}_{n-1}$ so that the diagram
% https://q.uiver.app/#q=WzAsNSxbMCwwLCJcXFBTaChcXHNjcntDfV97bi0xfSkiXSxbMCwxLCJcXFNodihcXHNjcntDfV97bi0xfSxKX3tuLTF9KSJdLFsyLDEsIlxcU2h2KFxcc2Nye0N9X3tufSxKX24pIl0sWzEsMSwiXFxzY3J7WH0iXSxbMiwwLCJcXFBTaChcXHNjcntDfV97bn0pIl0sWzEsMywicV97bi0xfSJdLFszLDIsImhfe259Il0sWzAsNCwicF9uXioiXSxbNCwyLCJzX3tufSJdLFswLDEsInNfe24tMX0iXV0=
\begin{equation}\label{eq:iterated hc diagram}
\begin{tikzcd}
	{\PSh(\scr{C}_{n-1})} && {\PSh(\scr{C}_{n})} \\
	{\Shv(\scr{C}_{n-1},J_{n-1})} & {\scr{X}} & {\Shv(\scr{C}_{n},J_n)}
	\arrow["{p_n^*}", from=1-1, to=1-3]
	\arrow["{s_{n-1}}", from=1-1, to=2-1]
	\arrow["{s_{n}}", from=1-3, to=2-3]
	\arrow["{q_{n-1}}", from=2-1, to=2-2]
	\arrow["{h_{n}}", from=2-2, to=2-3]
\end{tikzcd}\end{equation}
is homotopy-commutative.
\end{enumerate}
Indeed, first choose $\scr{C}_0$ with a left exact localization $L_0=q_0\colon\PSh(\scr{C}_0)\to\scr{X}$, and let $J_0$ be the trivial topology on $\scr{C}_0$ (so that $s_0=\id$), with $h_0$ the right adjoint of $q_0$. Assuming that $n\geq1$ and that this data has been constructed for $n-1$, consider the left exact localization
\[
L_{n-1}\coloneqq q_{n-1} s_{n-1}\colon \PSh(\scr{C}_{n-1})\to\scr{X}
\]
and use \cref{prop:compatible retract theorem} to obtain $p_n\colon\scr{C}_{n}\to\scr{C}_{n-1}$, $(\scr{C}_n,J_n)$, $s_n$, and $q_n\colon\Shv(\scr{C}_n,J_n)\to\scr{X}$ with a section $h_n$. By definition of $L_{n-1}$, the homotopy-commutative diagram of that result provides \cref{eq:iterated hc diagram}. We remark that for $n\geq1$, because $s_n p_n^*\simeq h_n L_{n-1}$, the section $h_n$ is induced from the colimit-preserving functor $s_n p_n^*$ by the localization $L_{n-1}$ and therefore preserves colimits.

Lift the following data to a $\Z_{\geq0}$-indexed diagram in $\Pr^L$:
\[
\Shv(\scr{C}_0,J_0)\xrightarrow{q_0}\scr{X}\xrightarrow{h_1}\Shv(\scr{C}_1,J_1)\xrightarrow{q_1}\scr{X}\xrightarrow{h_2}\Shv(\scr{C}_2,J_2)\xrightarrow{q_2}\scr{X}\to\cdots
\]
Since $q_nh_n\simeq\id$, the constant sequence $\scr{X}\xrightarrow{\id}\scr{X}\xrightarrow{\id}\cdots$ is cofinal in this diagram. Therefore, it induces a canonical equivalence
\[
\scr{X}\simeq\varinjlim\!\Big( \Shv(\scr{C}_0,J_0)\xrightarrow{h_1q_0}\Shv(\scr{C}_1,J_1)\xrightarrow{h_2q_1}\Shv(\scr{C}_2,J_2)\to\cdots \Big)
\]
in $\Pr^L$. On the other hand, lift \cref{eq:iterated hc diagram} to a morphism of $\Z_{\geq0}$-indexed diagrams in $\Pr^L$, and apply $\varinjlim$. We obtain the comparison functor on the right-hand side making each of the diagrams
% https://q.uiver.app/#q=WzAsNCxbMCwwLCJcXFBTaChcXHNjcntDfV97bn0pIl0sWzAsMSwiXFxTaHYoXFxzY3J7Q31fe259LEpfe259KSJdLFsxLDEsIlxcc2Nye1h9Il0sWzEsMCwiXFxTaHYoXFxMZXYocF4qXFxsYmwpLEpfez59KSJdLFswLDMsImlfbiJdLFszLDIsIlxcd3R7TH1fXFxpbmZ0eSJdLFswLDEsInNfbiJdLFsxLDIsInFfbiJdLFswLDIsIkxfbiIsMSx7ImxhYmVsX3Bvc2l0aW9uIjozMH1dXQ==
\[\begin{tikzcd}
	{\PSh(\scr{C}_{n})} & {\Shv(\Lev(p^*\lbl),J_{>})} \\
	{\Shv(\scr{C}_{n},J_{n})} & {\scr{X}}
	\arrow["{i_n}", from=1-1, to=1-2]
	\arrow["{s_n}", from=1-1, to=2-1]
	\arrow["{L_n}"{description, pos=0.3}, from=1-1, to=2-2]
	\arrow["{\wt{L}_\infty}", from=1-2, to=2-2]
	\arrow["{q_n}", from=2-1, to=2-2]
\end{tikzcd}\]
homotopy-commutative. Here we are using \cref{cor:colimit in presentable categories} as well as the notation of \cref{thm:localization colimit formula}. The latter result implies that $\wt{L}_\infty$ is a left exact localization.

We will finish the proof by determining the generators of the localization $\wt{L}_\infty$. First of all, for each presentable $\scr{D}$, (fully faithful) restriction
\[
\wt{L}^*_\infty\colon\Fun^L(\scr{X},\scr{D})\to\Fun^L(\Shv(\Lev(p^*\lbl),J_{>}),\scr{D})
\]
is the limit over the corresponding (fully faithful) restriction functors $s_n^*$. Passing to homotopy fibers,  we deduce that an object $F$ in the right-hand side above factors through $\wt{L}_\infty$ if and only if each restriction $Fi_n$ factors through $s_n$. This means precisely that the localization $\wt{L}_\infty$ is generated by the small set of all maps
\[
i_n S\to i_n\yo_{\scr{C}_n}(x)\qquad \text{$S\in J_n(x)$ is a covering sieve}.
\]
Since $i_n=s_{>}j_{n,!}$, the composite left exact localization
\[
\PSh(\Lev(p^*\lbl))\xrightarrow{s_{>}}\Shv(\Lev(p\lbl^*),J_{>})\xrightarrow{\wt{L}_\infty}\scr{X}
\]
is generated by the small set of such maps $j_{n,!}S\to j_{n,!}\yo_{\scr{C}_n}(x)=\yo(n,x)$, as well as a small set of sieves generating $s_{>}$. Observe that since each $p_n^*$ preserves monomorphisms, so too does each $j_{n,!}$ (\cref{rmk:description of free extensions}). Thus we have exhibited $\scr{X}$ as a left exact localization generated by a small set of monomorphisms, i.e. a topological localization, which completes the proof.
\end{proof}

\begin{remark}
For the sake of constructiveness, we record from the proof that a presentation of $\scr{X}$ as a topos is given by $\Shv(\Lev(p\lbl^*),J)$, where $J$ is the topology generated by $J_{>}$ as well as the free extensions $j_{n,!}J_n$ for each $n$.
\end{remark}

Here is a strong result which is a simple consequence of our main theorem and finite presentation.
\begin{corollary}[finite presentation for \inftytopoi]\label{cor:finite presentation for topoi}
Let $\scr{X}$ be an \inftytopos and $\scr{K}$ a small \inftycat with finite mapping anima. For any functor $X\lbl\colon\scr{K}\to\scr{X}$, we may choose a homotopy-commutative diagram
% https://q.uiver.app/#q=WzAsNCxbMCwxLCJcXHNjcntLfSJdLFsxLDEsIlxcc2Nye1h9Il0sWzEsMCwiXFxQU2goXFxzY3J7Q30pIl0sWzAsMCwiXFxQU2heXFxmaW4oXFxzY3J7Q30pIl0sWzIsMSwiTCJdLFswLDFdLFswLDMsIiIsMCx7InN0eWxlIjp7ImJvZHkiOnsibmFtZSI6ImRhc2hlZCJ9fX1dLFszLDIsIiIsMCx7InN0eWxlIjp7InRhaWwiOnsibmFtZSI6Imhvb2siLCJzaWRlIjoidG9wIn19fV1d
\[\begin{tikzcd}
	{\PSh^\fin(\scr{C})} & {\PSh(\scr{C})} \\
	{\scr{K}} & {\scr{X}}
	\arrow[hook, from=1-1, to=1-2]
	\arrow["L", from=1-2, to=2-2]
	\arrow[dashed, from=2-1, to=1-1]
	\arrow[from=2-1, to=2-2]
\end{tikzcd}\]
where $\scr{C}$ is a small \inftycat with finite mapping anima, and $L$ is a topological localization.
\begin{proof}
By \cref{thm:main theorem} we may choose a topological localization $L_1\colon\PSh(\scr{A})\to\scr{X}$. Its right adjoint $L_1^R$ gives a functor $L_1^R X\lbl$, which may be regarded as a presheaf over $\scr{K}^\op\times\scr{A}$. Now the claim follows immediately from \cref{thm:super general finite presentation}.
\end{proof}
\end{corollary}
\begin{example}
In particular, apply this with $\scr{K}$ an arbitrary small disjoint union of copies of $[1]$. This allows us to write any small collection of morphisms of $\scr{X}$ as the sheafification of morphisms of presheaves of finite anima.
\end{example}

\subsection{Proof of the retract lemma}

This section is devoted to the proof of the retract lemma (\cref{prop:compatible retract theorem}), which completes the proof of \cref{thm:main theorem}. Fix an \inftytopos $\scr{X}$ as well as a left exact accessible localization $q\colon\PSh(\scr{A})\to\scr{X}$ for some small \inftycat $\scr{A}$. Here is a rough outline:
\begin{enumerate}
\item Given a set of generators of $q$, choose a finite-valued lift $f\colon U\to V$ of the coproduct of these generators to presheaves over a new category $\scr{C}$ with a localization $L\colon\PSh(\scr{C})\to\scr{X}$. Apply the universal splitting result (\cref{prop:universal splitting square}) to obtain a splitting family $\varepsilon=\varepsilon_Z\colon KZ\to Z$ of $L$-equivalences of presheaves. 
\item Apply the technology of \cref{subsec:level site} to the sequence
\[
\PSh(\scr{C})\xrightarrow{K}\PSh(\scr{C})\xrightarrow{K}\cdots
\]
to obtain a localization $\wt{L}_\infty\colon\Shv(\Lev(K),J_{>})\to\scr{X}$. 
\item Extend the topology $J_{>}$ to $J$ on the level site to obtain the candidate section $\scr{X}\to\Shv(\Lev(K),J)$.
\item Prove that it is indeed a section.
\end{enumerate}

\begin{proof}[Proof (of \cref{prop:compatible retract theorem})] \textit{(1) Finite presentation of generators.}

Let $\{U_i\to V_i\}$ be a small set of generators for the localization $q$, and consider the coproduct 
\[
\overline{f}\colon\coprod_i U_i\to\coprod_i V_i.
\]
We only need that $\overline{f}$ presents the corresponding localization in $\LTop$ (\cref{ex:presented an LTop localization by one}). By the finite presentation lemma (\cref{thm:finite presentation lemma}), we may choose a functor $p\colon \scr{C}\to\scr{A}$ of small \inftycats so that the induced map
\[
p_!\colon\PSh(\scr{C})\to\PSh(\scr{A})
\]
is a topological localization, and $\overline{f}$ lifts along $p_!$ to a morphism $f\colon U\to V$ lying in $\PSh^\fin(\scr{C})$ with $p_!f\simeq\overline{f}$. We write $L\coloneqq qp_!$ for the composite left exact localization $\PSh(\scr{C})\to\scr{X}$, noting that $L$ inverts $f$ as $q$ inverts $\overline{f}$. According to \cref{prop:universal splitting square}, there is a cocontinuous endofunctor $K$ on $\PSh(\scr{C})$ equipped with a natural morphism $\varepsilon\colon K\to\id$ so that $L\varepsilon\colon LK\isoto L$, and $\varepsilon_f\colon Kf\to f$ factors through $1_U$ in $\Arr(\PSh(\scr{C}))$. 

\textit{(2) Constructing the level site.}

The former data is precisely the input to \cref{thm:localization colimit formula}, applied with the sequence
\[
\PSh(\scr{C})\xrightarrow{K}\PSh(\scr{C})\xrightarrow{K}\cdots,
\]
localizations $L$, and with compatibilities $L\varepsilon$. That result gives a left exact localization from the colimit
\[
\wt{L}_\infty\colon\Shv(\Lev(K),J_>)\to\scr{X}
\]
satisfying the formula $\wt{L}_{\infty}s_{>}(W)\simeq\varinjlim_{n}L(W_n)$ for any presheaf $W$ on the level site. The natural transformation $\varepsilon$ may be viewed as a lax natural transformation from $\big(\PSh(\scr{C})\xrightarrow{K}\PSh(\scr{C})\xrightarrow{K}\cdots\big)$ to $\big(\PSh(\scr{C})\xrightarrow{\id}\PSh(\scr{C})\xrightarrow{\id}\cdots\big)$, whose components are $\id$ and transitions are $\varepsilon\colon \id\circ K\to\id\circ\id$. By \cref{rmk:lax functoriality of level category}, this induces a functor
\[
\Lev(\varepsilon)\colon\Lev(K)\to\Lev(\id)\simeq\Z_{\geq0}^\op\times\scr{C},
\]
where the latter equivalence is \cref{ex:level category associated to id}. Denote by $\pi\colon\Lev(K)\to\scr{C}$ the composite projection to $\scr{C}$, which sends $(n,y)\mapsto y$, and a morphism $\alpha\colon(n+1,x)\to(n,y)$ to the class represented by $\yo(x)\xrightarrow{\alpha}K\yo(y)\xrightarrow{\varepsilon}\yo(y)$, due to the explicit description of lax functoriality. Note in particular that if $Z\in\PSh(\scr{C})$, then $\pi^*Z$ satisfies $(\pi^*Z)_n\simeq Z$ for all $n$, and the structural maps $K(\pi^*Z)_n\to (\pi^*Z)_{n+1}$ under these equivalences correspond to $\varepsilon\colon KZ\to Z$ (since we may check this on representables). 

We now show that the functor $s_{>}\pi^*\colon\PSh(\scr{C})\to\Shv(\Lev(K),J_>)$ inverts $f$. This is a consequence of the fact that $Kf\to f$ factors through $1_U$ in the arrow category and the colimit formula for $s_{>}$. We continue to use the notation $i_n\colon\PSh(\scr{C})\to\Shv(\Lev(K),J_>)$ for the sheafified extensions. By \cref{lem:colim presentation of a level presheaf}, we have a canonical equivalence
\[
s_{>}\pi^*f\simeq\varinjlim_{n\geq0} i_n(\pi^*f)_n\simeq\varinjlim_{n\geq0} i_n(f)
\]
in $\Arr(\Shv(\Lev(K),J_{>}))$, as colimits therein are computed pointwise. The transition maps in the right-hand diagram are given by 
\[
i_n(f)\simeq i_{n+1}(Kf)\xrightarrow{i_{n+1}(\varepsilon_f)}i_{n+1}(f),
\] 
each of which factors through $1_{i_{n+1}(U)}$. Therefore we may expand the sequence to
\[
i_0(f)\to 1_{i_1(U)}\to i_1(f)\to 1_{i_2(U)}\to\cdots,
\]
in which the original sequence is cofinal. However, the composed sequence of identities is also cofinal, and we deduce that
\[
s_{>}\pi^*f\simeq\varinjlim_{n\geq0}1_{i_{n+1}(U)}
\]
is an equivalence, being a colimit of equivalences.

\textit{(3) Construction of the section}

Consider the composite $\rho\colon\Lev(K)\xrightarrow{\pi}\scr{C}\xrightarrow{p}\scr{A}$; we want to construct a diagram:
% https://q.uiver.app/#q=WzAsNSxbMCwwLCJcXFBTaChcXHNjcntBfSkiXSxbMSwwLCJcXFBTaChcXExldihLKSkiXSxbMSwxLCJcXFNodihcXExldihLKSxKKSJdLFswLDEsIlxcc2Nye1h9Il0sWzIsMCwiXFxTaHYoXFxMZXYoSyksSl97Pn0pIl0sWzAsMSwiXFxyaG9eKiJdLFsxLDIsInNfSiIsMl0sWzMsMiwiIiwxLHsic3R5bGUiOnsiYm9keSI6eyJuYW1lIjoiZGFzaGVkIn19fV0sWzAsMywicSIsMl0sWzQsMiwiIiwxLHsic3R5bGUiOnsiYm9keSI6eyJuYW1lIjoiZGFzaGVkIn19fV0sWzEsNCwic18+Il1d
\begin{equation}\label{eq:tmp proof of retract 1}\begin{tikzcd}[sep=scriptsize]
	{\PSh(\scr{A})} & {\PSh(\Lev(K))} & {\Shv(\Lev(K),J_{>})} \\
	{\scr{X}} & {\Shv(\Lev(K),J)}
	\arrow["{\rho^*}", from=1-1, to=1-2]
	\arrow["q"', from=1-1, to=2-1]
	\arrow["{s_>}", from=1-2, to=1-3]
	\arrow["{s_J}"', from=1-2, to=2-2]
	\arrow[dashed, from=1-3, to=2-2]
	\arrow["{h}", dashed, from=2-1, to=2-2]
\end{tikzcd}\end{equation}
Indeed, we have just shown that $s_{>}\pi^*$ inverts $f$ but it may not invert $p^*p_!f$, so $s_{>}\rho^*$ may not yet invert $\overline{f}$. We fix this by extending the topology $J_{>}$ to $J$.

The localization $p_!$, being topological, is generated by a small set of monomorphisms $\{u_i\}$ in $\PSh(\scr{C})$. Take $J$ to be the smallest topology containing $J_{>}$ and inverting $\{\pi^* u_i\}$, by \cref{rmk:adding sieves}. Now $s_{J}\pi^*\colon\PSh(\scr{C})\to\Shv(\Lev(K),J)$ factors by $p_!$ through $\PSh(\scr{A})$, which means that $s_J\pi^*$ applied to the unit $\id\to p^*p_!$ gives an equivalence, since $p_!$ was already a (reflective) localization.

This unit therefore induces $s_J\pi^*f\isoto s_J\pi^* p^*p_! f\simeq s_J\rho^*\overline{f}$ in the arrow category, and since $s_J$ factors through $s_{>}$, step (2) proves that both sides are equivalences. As $s_J\rho^*$ is a colimit-preserving left exact functor, it factors through $q$, giving the lower arrow $h\colon\scr{X}\to\Shv(\Lev(K),J)$ in \cref{eq:tmp proof of retract 1}. To complete \cref{prop:compatible retract theorem}, we have to show that $h$ is a homotopy section of a left exact localization.

\textit{(4) Verification of the retraction}

Consider the left exact localization $L_\infty\coloneqq\wt{L}_\infty s_{>}$. Precomposing with $\pi^*$, the colimit formula gives
\[
L_\infty\pi^*(Z)\simeq\varinjlim_n L(Z)\simeq L(Z),
\]
so $L_\infty\pi^*\simeq L$; indeed, the transition maps are precisely
\[
LZ\xrightarrow{(L\varepsilon)^{-1}}LKZ\xrightarrow{L\varepsilon}LZ
\]
by construction. Since $L$ factors through  $p_!$, it follows that $L_\infty$ inverts the monomorphisms $\{\pi^* u_i\}$, and thus any pullbacks of these by left exactness. The description of \cref{rmk:adding sieves} (see Footnote~\ref{fn:quasitopology}) means that $L_\infty$ factors by $s_J$ through a cocontinuous functor $r\colon\Shv(\Lev(K),J)\to\scr{X}$. Limits of sheaves are computed in $\PSh(\Lev(K))$, so $r$ is left exact; the equivalence $L_\infty\simeq r s_J$ means that $s_J^R r^R\simeq L_\infty^R$ is fully faithful. So $r$ is a left exact localization. Finally, the equations
\[
s_J\rho^*\simeq hq\qquad rs_J\simeq L_\infty\qquad L_\infty\pi^*\simeq L=qp_!\qquad \rho^*=\pi^*p^*
\]
have the formal consequence that
\[
rhq\simeq rs_J\rho^*\simeq L_\infty\pi^*p^*\simeq qp_!p^*\simeq q.
\]
Since $q$ was a reflective localization we conclude that $r$ retracts $h$.
\end{proof}

\newpage

\section*{Use of artificial intelligence}

This project began when the author found the site presentation of the \inftycat of parameterized spectra described in \cref{subsec:example of parameterized spectra}. Later, the author used the large-language model GPT-6.2 Astra to verify this example, and in the same conversation the model suggested a technique to generalize the example to all \inftytopoi. 

Two ideas from the original sketch remain in \cref{prop:compatible retract theorem}. The first is the construction of a universal splitting family associated to a morphism of presheaves (now a special case of \cref{prop:universal splitting square}). The second is the reduction to presheaves valued in finite anima (\cref{thm:finite presentation lemma}), using the graded simplicial category of \cref{defn:associated graded simplicial cat}.

The author subsequently developed the theory of topological flat covers and the level site construction without substantive use of large-language models, and used them to give new proofs of all of the major steps. The current statements and proofs now differ significantly from the original sketch. Finally, all text appearing in this paper has been written solely by the author, who assumes responsibility for its correctness.

\bibliographystyle{amsalpha}
\bibliography{bibliography}
\end{document}